\PassOptionsToPackage{dvipdfm}{graphicx}
\documentclass[11pt]{amsart}
\usepackage{graphicx} 
\usepackage{wrapfig}
\usepackage{listings}
\usepackage[text={6.5in,9.5in}, centering, letterpaper, dvips]{geometry}

\usepackage{bmpsize}

\usepackage{color, multirow, latexsym, xcolor}

\usepackage[T1]{fontenc}
\usepackage[utf8]{inputenc}
\usepackage[english]{babel}

\usepackage{mathtools, amsmath,amssymb, amscd, amsthm, mathrsfs, url ,pinlabel, verbatim, lipsum}
    \newcommand{\Z}{\mathbb{Z}}
    \newcommand{\R}{\mathbb{R}}
    \newcommand{\C}{\mathbb{C}}
    
    \newcommand\Q{\mathbb{Q}}
    \newcommand\CQ{\mathcal{C}_{\mathbb{Q}}}
    \newcommand\CT{\widetilde{\mathcal{C}}}
    \newcommand\CTQ{\widetilde{\mathcal{C}}_{\mathbb{Q}}}
    \newcommand\rhostar{{\rho_*}}

    \renewcommand{\phi}{\varphi}
    \renewcommand{\epsilon}{\varepsilon}

\usepackage{bbm}
\theoremstyle{definition}
    \newtheorem{Def}{Definition}[section]
    \newtheorem{Oss}[Def]{Remark}
    \newtheorem{Teo}[Def]{Theorem}
    \newtheorem{Prop}[Def]{Proposition}
    \newtheorem{Lemma}[Def]{Lemma}
    \newtheorem{Cor}[Def]{Corollary}

    \newtheorem{ques}[Def]{Question}

\usepackage{microtype}
\usepackage{float}

\DeclarePairedDelimiter\abs{\lvert}{\rvert}%
\DeclarePairedDelimiter\norm{\lVert}{\rVert}%

\makeatletter
\let\oldabs\abs
\def\abs{\@ifstar{\oldabs}{\oldabs*}}
\let\oldnorm\norm
\def\norm{\@ifstar{\oldnorm}{\oldnorm*}}
\makeatother

\usepackage{caption, tikz, tikz-cd, setspace, enumitem}

\usetikzlibrary{positioning, arrows.meta, knots, braids}

\usepackage{hyperref}

\usepackage{mathtools}

\usepackage{braket}

\usepackage[autostyle, italian=guillemets]{csquotes}
\usepackage[backend=biber, style=alphabetic, hyperref]{biblatex}
\title{Equivariant signature jumps on the equivariant $\mathbb{Q}$-concordance group}

\author{Giuseppe Emanuele Ielo}
\email{\url{giuseppe.ielo.99@gmail.com}}

\nocite{CO93}

\date{}
\begin{document}

\begin{abstract}
	We use the Blanchfield form (building up on the work of \cite{MP}) to define a new notion of equivariant signature jumps on the equivariant algebraic concordance group, proving that these jumps are in fact invariants for equivariant $\mathbb{Q}$-concordance and that provide a lower bound for the equivariant rational $4$-genus. This result implies the existence of a subgroup of the equivariant rational concordance group, contained in the kernel of $\mathfrak{f}_\Q$, which surjects onto $\Z^\infty$ (see \cite[Remark 6]{diprisa2024}). We then prove that they coincide with those defined by Di Prisa \cite{DP24}.
\end{abstract}

\maketitle
\section{Introduction}\label{sec:introdution}
The definition of Levine--Tristram signature for a knot $K$ in $S^3$ dates back to the sixties \cite{Lev69}. To each oriented knot, it associates a function $\sigma_K\colon S^1\to \Z$. One way to define this function is via a Seifert matrix, while a different approach uses the \textit{Blanchfield pairing} associated with the knot. These signatures are \textit{knot concordance invariants}. The \textit{concordance group of knots} is the abelian group of oriented knots modulo concordance (see Section \ref{subsec: concordanceandQconcordance}) under the operation induced by the connected sum. In fact, these signatures represent an invariant of rational concordance of knots e (see \cite{CK02} and \cite[Section 4]{Con19}). The notion of \textit{rational concordance} was first introduced by Kawauchi in his unpublished note \cite{Kaw80}, then further developed by the same Kawauchi \cite{Kaw09}, Cochran, Franklin, Hedden and Horn \cite{CFHH} and also by Cha in his monograph \cite{Cha06}. The \textit{rational concordance group} $\mathcal{C}_\mathbb{Q}$ is the group of oriented knots up to rational concordance. 

Recently, there has been a growing interest in the notion of \textit{equivariant concordance}. A knot $K$ is \textit{invertible} if there exists an orientation-preserving homeomorphism $\rho\colon S^3 \to S^3$ which sends $K$ to its reverse $r(K)$. If moreover $\rho$ is a locally linear involution, $K$ is called \textit{strongly invertible}. In \cite{Sak86}, Sakuma introduced the notion of \textit{equivariant sliceness} for this class of knots. Similarly to the classical case, this leads to the definition of a new group, called \textit{equivariant concordance group} and denoted by $\CT$, that is the set of the classes of directed strongly invertible knots up to equivariant concordance. The focus moved to defining a new notion of signatures for a knot in this new context. In this sense, some results can be found in \cite{AB24, DP24}.
In particular, in \cite{DP24} Di Prisa defined \textit{equivariant signatures} and \textit{equivariant signature jumps} for strongly invertible knots dependent on a parameter $\lambda \in \R$, proving that these in fact coincide with the Levine--Tristram signatures if $\lambda \leq 0$. Moreover, he shows that these new invariants are independent of both Levine--Tristram and Alfieri--Boyle signatures for $\lambda > 0$.

In \cite{diprisa2024}, the authors merge the notions of equivariant concordance and $\mathbb{Q}$-concordance, defining the \textit{equivariant $\mathbb{Q}$-concordance group} $\CTQ$. A strongly invertible knot $(K,\rho)$ is \textit{equivariant $\mathbb{Q}$-slice} if $K$ bounds an equivariant locally flat disc that is properly embedded in a $\mathbb{Q}$-homology ball.
It is a natural question whether Di Prisa's equivariant signatures and signature jumps extend to this context. However, since the definition of these signatures relies on \textit{butterfly links} (see \cite[Section 4]{DP24} for more details), as remarked in\cite[Remark 3]{diprisa2024}, they do not automatically vanish on equivariant rational slice knots. 

Our first theorem provides a new invariant for the equivariant $\mathbb{Q}$-concordance group. Following \cite{Kearton79, Kearton2000} and the survey \cite[Section 4]{Con19}, given $z\in \R,z \ne \pm 1$, we will define equivariant signature jumps $\widetilde{\mathcal{J}}_{z}(K)$ for a knot $K$ via its Blanchfield pairing, showing that they coincide with those introduced by Di Prisa (Corollary \ref{cor: recover}). 

\begin{Teo}\label{thm: principal}
	For every $z > 0, z\ne 1$, the equivariant Blanchfield jump $\widetilde{\mathcal{J}}_z$ is an invariant for the equivariant $\mathbb{Q}$-concordance group.
\end{Teo}


\subsection{Applications}
The four concordance groups fit in the following commutative diagram:
\[
\begin{tikzcd}
\CT \arrow{r}{\Psi} \arrow[swap]{d}{\mathfrak{f}} & \CTQ \arrow{d}{\mathfrak{f}_\Q} \\%
\mathcal{C} \arrow{r}{\psi}& \CQ
\end{tikzcd}
\]

where the horizontal maps are surjective, and the vertical maps are called \textit{forgetful maps}, which forget additional structure. Di Prisa and Savk recently proved in \cite[Theorem D]{diprisa2024} that $\ker(\mathfrak{f}_\Q)$ has a subgroup which surjects onto $(\Z/2\Z)^\infty$. See \cite[Section 1]{diprisa2024} for other results on the maps in the diagram, in particular on the map $\psi$. By using our new equivariant Blanchfield jumps, we can prove a stronger result, suggested in \cite[Remark 6]{diprisa2024}.

\begin{Teo}\label{thm: infinitesubgroup}
	There exists a subgroup in $\ker \mathfrak{f}_\Q$ of $\widetilde{\mathcal{C}}_\mathbb{Q}$ which surjects onto $\Z^\infty$.
\end{Teo}  

Another application is about the \textit{equivariant rational $4$-genus} of strongly invertible knots. Levine--Tristram signatures provide a lower bound for the \textit{$4$-genus} of a knot, namely, the minimal genus of a locally flat and properly embedded surface in the $4$-ball bounded by the knot. In the equivariant environment, the \textit{equivariant $4$-genus} of a strongly invertible knot $(K,\rho)$ is the minimal genus of a smoothly and properly embedded surface $\Sigma\subset B^4$ bounding $K$ invariant under the involution on $B^4$ that extends $\rho$. Dai, Mallik and Stoffregen \cite{DMS23} proved that the smooth equivariant $4$-genus can be arbitrarily large for slice knots. Miller and Powell \cite[Theorem 1.2]{MP} find a new lower bound for the equivariant $4$-genus, implying that also the topological equivariant $4$-genus of strongly invertible slice knots can be arbitrarily large. In \cite[Theorem 7.7]{DP24}, the author derives a new lower bound for the equivariant $4$-genus which uses his equivariant signature jumps.

We aim to find a bound for the \textit{equivariant rational $4$-genus} $\widetilde{g}_4^\mathbb{Q}(K)$  of a strongly invertible knot $(K,\rho)$, that is the minimal genus of a locally flat surface $\Sigma$ properly embedded in a $\Q$-homology $4$-ball $W$  bounding $K$ and invariant under the involution on $W$ that extends $\rho$.

\begin{Teo}\label{thm: rationallowerbound}
	Let $(K,\rho_K)$ be an oriented knot in $S^3 = \partial W$, where $W$ is a rational $4$-ball, and let $\widetilde{g}_K^\mathbb{Q}$ be the genus of a surface $\Sigma$ properly embedded in $W$ such that $\partial\Sigma = K$ and $\Sigma$ is invariant under the involution $\rho$ of $W$ which extends $\rho_K$. Then for every $z> 0, z\ne 1$, we have
	\[
		\widetilde{g}_4^\mathbb{Q}(K) \ge \frac{\abs{\widetilde{\mathcal{J}}_z(K)} - 2k_z}{4},
	\]
	where $k_z$ is the maximal generating rank of any submodule $P$ of $H_{p_z(t)}$ which satisfies $\mathcal{B}\ell_K(x,y) = \mathcal{B}\ell_K(x,(\rho_K)_*y) = 0$ for every $x,y \in P$.
	
	If the complexity $n$ is odd, then the result holds for every $z<0, z\ne -1$.
\end{Teo}

As a consequence, the applications of \cite[Theorem 1.2]{MP} can be extended to the rational equivariant case. In particular, if $K$ is a strongly invertible knot such that $\Delta_K(t)$ is square-free, then the term $k_z$ vanishes.
\begin{ques}
	Is it possible to remove the constraint on $\Delta_K(t)$ to get the vanishing of $k_z$?
\end{ques}

\subsection*{Organisation}
In Section \ref{sec:knot concordance and blanchfield forms} we recall different notions of concordance of knots, and the definition of Blanchfield forms associated with a knot, together with the classical definition of Blanchfield signatures. In Remark \ref{rmk: newbound} we prove that the bound derived by Di Prisa for the equivariant slice genus of a knot can be improved. In Section \ref{sec: newsignatures} we introduce new equivariant signatures via Blanchfield pairings and prove that they are, in fact, invariant for equivariant $\mathbb{Q}$-concordance. Section \ref{sec: rationalequivariant4genus} is devoted to finding a lower bound on the equivariant rational $4$-genus by using the equivariant Blanchfield signatures. In Section \ref{sec: fromminetodiprisa} we prove that the signatures defined by Di Prisa can be recovered by the equivariant Blanchfield signatures.

\section{Knot concordance and Blanchfield forms}\label{sec:knot concordance and blanchfield forms}
\subsection{Concordance and $\mathbb{Q}$-concordance}\label{subsec: concordanceandQconcordance}
We briefly recall the notions of concordance group and rational concordance group.

Let $K$ be an oriented knot in $S^3$ and let $B^4$ be the $4$-ball bounded by $S^3$. We say that $K$ is \textit{slice} if $K$ bounds a properly embedded locally flat disc $D^2\subset B^4$. Two knots $K,J$ are \textit{concordant} if there exists a locally flat properly embedded annulus $S^1\times I \subset S^3\times I$ such that $\partial(S^3\times I, C) = (S^3,K) \cup -(S^3,J)$. The \textit{concordance group} is defined as the set $\mathcal{C}$ of knots with the connected sum up to concordance.
\vspace{5mm}

A knot $K$ is \textit{$\mathbb{Q}$-slice} if it bounds a disc $D$ locally flat properly embedded in a $\mathbb{Q}$-homology $4$-ball (a $4$-manifold with the rational homology of the $4$-ball). Two knots $K,J$ are \textit{$\mathbb{Q}$-concordant} if there is a pair of manifolds $(W,A)$ satisfying the following conditions:
\begin{enumerate}
	\item [$1.)$] $W$ is a $\mathbb{Q}$-homology cobordism from $S^3$ to itself, i.e., $H_*(W;\mathbb{Q}) \simeq H_*(S^3\times [0,1];\mathbb{Q})$,
	\item [$2.)$] $A$ is a submanifold of $W$ with $A\cong S^1\times [0,1]$ and $\partial A \cong K \cup (- J)$. 
\end{enumerate}
Similarly to the integral case, we define the \textit{rational concordance group} as the set of knots up to rational concordance, together with the connected sum.

\begin{Oss}
	The main difference between the integral and the rational case is represented by the \textit{complexity}. If $(K,\rho)$ is a strongly invertible knot in $S^3$ and $\Sigma$ is a locally flat surface properly embedded in a $\mathbb{Q}$-homology $4$-ball with boundary $S^3$ such that $\partial \Sigma = K$, the complexity $n$ of $\Sigma$ is an integral number which represents the class of its meridian. In the classical context, we have $n = 1$.
\end{Oss}
%
%
\subsection{Blanchfield forms}\label{subsec: blanchfield forms}
Let $K$ be an oriented knot in $S^3$ and let $X_K^{^\infty}$ be the infinite cyclic cover of the exterior of the knot, $X_K$. Since $\Z$ acts by translation on $X_K^{^\infty}$, the homology $H_1(X_K^{^\infty},\mathbb{Q})$ has a natural structure of $\mathbb{Q}[t^{\pm 1}]$-module. This module is called \textit{(rational) Alexander module} and it is known to be finitely generated and torsion. Using local coefficients, the Alexander module can also be written as
\[
	\mathcal{A}(K) = H_1(X_K,\mathbb{Q}[t^{\pm 1}]).
\]
If $A$ is a Seifert matrix for $K$ associated to a Seifert surface $F$, then by \cite[Theorem 1.3, Theorem 1.4]{FP17} we have that the Alexander module can be expressed as the quotient
\[
	\mathcal{A}(K) \cong \frac{H_1(F;\mathbb{Q})\otimes \mathbb{Q}[t^{\pm 1}]}{(tA - A^T)(H_1(F;\mathbb{Q})\otimes \mathbb{Q}[t^{\pm 1}])}.
\]

Moreover, under this identification the \textit{Blanchfield pairing} $\mathcal{B}\ell_K\colon \mathcal{A}(K) \times \mathcal{A}(K) \to \mathbb{Q}/\Lambda$ on $\mathcal{A}(K)$ is equivalent to
\[
	\mathcal{B}\ell_K(x,y) = x^T(1-t)(A - tA^T)^{-1} \bar{y}.
\]
This map is Hermitian (that is, $\mathcal{B}\ell_K(x,y) = \overline{\mathcal{B}\ell_K(y,x)}$), nondegenerate and \textit{sesquilinear}: namely, $\mathcal{B}\ell_K(px,qy) = p\mathcal{B}\ell_K(x,y)\bar{q}$ for every $p,q\in \Lambda$. Given two oriented knots $K_0, K_1$, it is immediate to see that the Alexander module and the Blanchfield pairing of the connected sum $K_0\# K_1$ are given by $(\mathcal{A}(K_0)\oplus \mathcal{A}(K_1), \mathcal{B}\ell_{K_0} \oplus \mathcal{B}\ell_{K_1})$.

\begin{Oss}
	Although in this paper we will work with rational and real coefficients, it is worth noting that an analogous structure also holds if we use the ring of integral Laurent polynomials $\Z[t^{\pm 1}]$. In that case, we talk about an \textit{integral Alexander module} and \textit{integral Blanchfield pairing}.
\end{Oss}
\begin{Def}\label{def: metaboliser}
	A \textit{metaboliser} for the Blanchfield pairing $\mathcal{B}\ell_K$ is a $\mathbb{Q}[t^{\pm 1}]$-submodule $P < \mathcal{A}(K)$ such that 
	\[
		P = P^\perp = \{x\in \mathcal{A}(K) : \mathcal{B}\ell_K(x,y) = 0 \text{ for all }x\in P\}.
	\]
	and $\dim_\Q \mathcal{A}(K) = 2\dim_\Q P$.
\end{Def}
%
%
\subsection{Classical signatures via Blanchfield pairings}\label{subsec: Signatures via Blanchfield}
As mentioned before, Levine--Tristram signatures can be defined via the Blanchfield pairing associated with a knot. We now recall their construction (see \cite{Con19} for details), since it will be useful in Section \ref{sec: newsignatures}. For the sake of simplicity, we will work with $\Lambda = \R[t^{\pm 1}]$.

Since $\Lambda$ is a PID, the structure theorem for modules over a PID implies
\[
	\mathcal{A}(K) \cong \bigoplus_{p(t)} H_{p(t)} \oplus \bigoplus_{q(t)}(H_{q(t)}\oplus H_{q(t^{-1})}),
\]
where $p(t)$ is an irreducible symmetric factor in $\Lambda$ of $\Delta_K(t)$ and $H_{p(t)}$ is the $p$-primary part. We can write each $H_{p(t)} = \oplus_{i = 1}^m H_{p(t)}^r$, where $H_{p(t)}^r = (\Lambda/p(t)^r\Lambda)^{d_r}$. Finally, define
\[
	V_{p(t)}^r = H_{p(t)}/p(t)H_{p(t)},
\]
that has a structure of vector space over $\R(\xi) \cong \mathbb{C}$, where $\xi$ is a root for $p(t)$.

Let $0 < \theta < \pi$ and let $p_\theta(t) = t -2\cos\theta + t^{-1}$ be a symmetric irreducible factor of $\Delta_K(t)$ with root $\omega = e^{i\theta}$. 
\begin{Def}\label{def: blanchfieldpairing}
	The Blanchfield form $\mathcal{B}\ell_K$ defines a map 
	\[
		bl_{r,p_\theta(t)}(K)\colon V_{p_\theta(t)}^r\times V_{p_\theta(t)}^r \to \C, \qquad ([x],[y]) \mapsto \mathcal{B}\ell_K(p_\theta(t)^{r-1}x,y) \in \Lambda/p_\theta(t) \cong \mathbb{C},
	\]
	that is well defined, bilinear, hermitian form over $V_{p_\theta(t)}^r$.
\end{Def}


\begin{Def}
	Let $0 < \theta < \pi$ and $r  > 0$. The \textit{Blanchfield signature} $\sigma_{r,p_\theta}$ is defined as the signature of the pairing $bl_{r,p_\theta(t)}(K)$:
	\[
		\sigma_{r,p_\theta}(K) = \text{sign}(bl_{r,p_\theta(t)}(K)).
	\]
\end{Def}
In \cite{Lev89}, Levine proved a result that links these signatures with Levine-Tristram signatures.
\begin{Teo}\cite[Theorem 2.3]{Lev89}
	Let $\omega = e^{i\theta} \in S^1\setminus\{1\}$ be a root of the Alexander polynomial $\Delta_K(t)$ of the knot $K$, and let $\omega_-,\omega_+$ two elements of $S^1\setminus\{1\}$ which are not roots for $\Delta_K(t)$. Suppose that $\omega$ is the only root lying on the arc of $S^1$ connecting $\omega_-$ and $\omega_+$. Then
	\begin{align*}
		& \sigma_K(\omega_+)  - \sigma_K(\omega_-)  = 2\sum_{r\text{ odd}} \sigma_{r,p_\theta}(K), \\
		& \sigma_K(\omega) = \frac{1}{2}(\sigma_K(\omega_+) - \sigma_K(\omega_-)) - \sum_{r\text{ even}} \sigma_{r,p_\theta}(K).
	\end{align*}
\end{Teo}
Furthermore, Levine \cite[Corollary 1.7]{Lev89} proved that $\sum_{r\text{ odd}} \sigma_{r,p_\theta}(K)$ is in fact a concordance invariant for every $0 < \theta < \pi$.
%
%
\subsection{Invariance for $\mathbb{Q}$-concordance}\label{subsec: invarianceQconcordance}
We aim to prove that Blanchfield signature jumps are in fact invariants for $\mathbb{Q}$-concordance, following the discussion in \cite[Section 3]{Cha06}. 

Let $K\subset S^3$ be a knot. If $\mathcal{B}\ell_K(t)$ is the Blanchfield pairing associated with $K$ defined on the Alexander module $\mathcal{A}(K)$, then we denote by $\mathcal{B}\ell_K(t^n)$ the induced form on the module 
\[
	\mathcal{A}_n(K) = \mathcal{A}(K) \otimes_\Lambda \Lambda_n,
\] 
where the right-hand module $\Lambda_n$ is the module $\Lambda$ with a module over itself via $t \mapsto t^n$. 
More explicitely, if $x,y\in \mathcal{A}(K)$, then $\mathcal{B}\ell_K(t)(x,y) = \frac{p(t)}{q(t)} \mod\Lambda$ and
\[
	\mathcal{B}\ell_K(t^n)(x\otimes 1, y\otimes 1) =  \frac{p(t^n)}{q(t^n)} \mod\Lambda_n.
\]

By \cite[Remark 3.9]{Cha06}, if $\Delta_K(t)$ is the order of $\mathcal{A}(K)$, then $\Delta_K(t^n)$ is the order of the module $\mathcal{A}_n(K)$.

\begin{Teo}\label{thm: signatureQsliceness} \cite{Cha06,CK02}
	If $K\subset S^3$ be a $\mathbb{Q}$-slice knot, then $J_\theta(K) = \frac{1}{2}\sum_{r\text{ odd}}\sigma_{r,\theta}(K) = 0$. In particular, for $0 < \theta < \pi$ the jump $J_\theta$ is an invariant for rational knot concordance.
\end{Teo}

	

%
	
	
	
%
%
\subsection{Equivariant concordance group}\label{subsec: equivariantconcordancegroup}
We now turn our attention to the equivariant context. We recall the definition of the equivariant concordance group (for more details see  \cite{Sak86}) and of Di Prisa's equivariant signature jumps.
\vspace{5mm}

A \textit{strongly invertible} knot $K$ with \textit{strong inversion} $\rho$ is a knot $K\subset S^3$ together with an orientation-preserving homeomorphism $\rho\colon S^3 \to S^3$ such that $\rho(K) = rK$ and $\rho$ has order two.

Let $(K,\rho)$ be a strongly invertible knot. The resolution of the Smith conjecture \cite{Morgan84}, the set of fixed points of $\rho$, $Fix(\rho)$, is an unknotted $S^1$ and $K$ intersects $Fix(\rho)$ in exactly two points. These two points separate $Fix(\rho)$ in two \textit{half axes}.
\begin{Def}
	We say that the choice of one of the two half-axes $h$ and an orientation of $Fix(\rho)$ is a \textit{direction} of $(K,\rho)$. A \textit{directed strongly invertible knot} is the triple $(K,\rho,h)$.
\end{Def}

\begin{figure}[ht]
	\centering
	\begin{tikzpicture}

		\node[anchor=south west,inner sep=0] at (0,0){\includegraphics[width=0.5\linewidth]{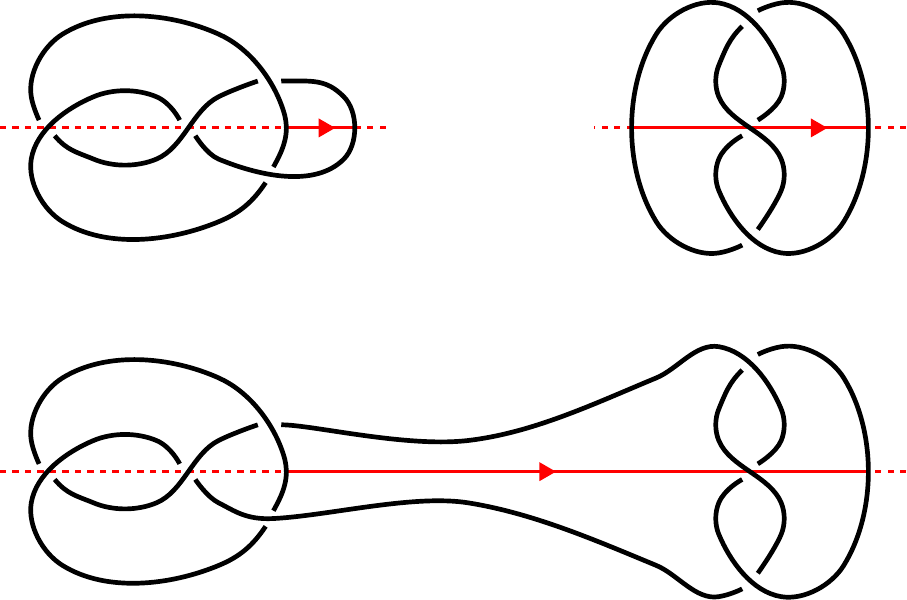}};
		\draw (4.3,2.3) node[scale=2] (a) {$=$};
		\draw (4.3,4.5) node[scale=2] (b) {$\widetilde{\#}$};
	\end{tikzpicture}
    	\caption{An example of equivariant connected sum.}
    	\label{fig:conn_sum}
\end{figure}

Observe that the choice of a direction of $Fix(\rho)$ induces an order of the intersection points of $Fix(\rho)\cap K$.
\begin{Def}
	Let $K$ and $J$ be two directed strongly invertible knots. The \textit{equivariant connected sum} $K\widetilde{\#} J$ is the directed strongly invertible knot obtained by performing the connected sum in the second fixed point of $K$ and the first fixed point of $J$, gluing the axes compatibly with their orientations, and choosing the half-axis of the sum to be the union of the half-axes of the two components, as illustrated in Figure \ref{fig:conn_sum}.
\end{Def}

\begin{Def}
	A directed strongly invertible knot $(K,\rho,h)$ is \textit{equivariantly slice} if $K$ bounds a locally flat disc $D\in B^4$, invariant with respect to a locally linear involution on $B^4$ that extends $\rho$. The \textit{equivariant slice genus} of $(K,\rho)$ is defined as 
	\[
		\widetilde{g}_4(K) = \min_\Sigma \text{genus}(\Sigma),
	\]
	where $\Sigma$ ranges among the orientable locally flat surfaces in $B^4$ bounded by $K$ and which are invariant under the involution on $B^4$ which extends $\rho$.
\end{Def}
\begin{Def}
	Two directed strongly invertible knots $(K_0,\rho_0,h_0), (K_1,\rho_1,h_1)$ are \textit{equivariantly concordant} if there exists a locally flat properly embedded surface $C\cong S^1\times [0,1] \subset S^3\times [0,1]$ which satisfies the following conditions:
	\begin{itemize}
		\item $C$ is invariant with respect to some locally linear involution $\rho$ of $S^3\times [0,1]$,
		\item $\partial(S^3\times [0,1],C) = (S^3,K_0) \cup -(S^3,K_1)$,
		\item $\rho$ is the extension of the strong inversion $\rho_0\sqcup \rho_1$,
		\item the orientations of $h_0$ and $-h_1$ induce the same orientation on $Fix({\rho})$, and $h_0,h_1$ are contained in the same component of $Fix(\rho)\setminus C$. 
	\end{itemize}
\end{Def}
The \textit{equivariant concordance group} $(\widetilde{\mathcal{C}},\widetilde{\#})$ is given by the set of classes of strongly invertible knots up to equivariant concordance. The inverse of $(K,\rho,h)$ is given by $K^{-1} = m(i(K)) = (mK,\rho,-h)$, where $-h$ is given by $h$ with reversed orientation.
The group $\widetilde{\mathcal{C}}$ was recently proved to be nonabelian and nonsolvable \cite{DP22}.
\vspace{5mm}

In \cite{diprisa2024}, the authors introduce a notion that merges the equivariant and the rational environments. A strongly invertible knot $(K,\rho_K)$ in $S^3$ is \textit{equivariant $\mathbb{Q}$-slice} if it bounds a locally flat disc $D$ properly embedded in a rational homology $4$-ball $W$, such that $D$ is fixed by the involution $\rho$ on $W$ that extends $\rho_K$.
\begin{Def}
	Two directed strongly invertible knots $(K_0,\rho_0,h_0), (K_1,\rho_1, h_1)$ are \textit{equivariantly $\mathbb{Q}$-concordant} if there exists a pair $(W,A)$ of locally flat manifolds such that:
	\begin{itemize}
		\item $H_*(W;\mathbb{Q}) \cong H_*(S^3\times [0,1];\mathbb{Q})$,
		\item $A\cong S^1\times [0,1]$ is a submanifold of $W$ and $\partial A \cong -(K_0)\cup K_1$,
		\item there exists an involution $\rho$ on $W$ that extends $\rho_0,\rho_1$ and such that $\rho(A) = A$,
		\item the orientations of $-h_0$ and $h_1$ induce the same orientation on $Fix(\rho)$ and $h_0,h_1$ lie in the same component of $Fix(\rho)\setminus A$.
	\end{itemize}
\end{Def}
The \textit{equivariant $\mathbb{Q}$-concordance group} $\widetilde{\mathcal{C}}_\mathbb{Q}$ is defined as the set of directed strongly invertible knots in $S^3$ up to equivariant $\mathbb{Q}$-concordance, together with the equivariant connected sum. 
%
%
\subsection{Di Prisa's equivariant signatures and equivariant signature jumps}\label{subsec:diprisasignaturesandjumps}
We recall the definition of equivariant signatures and equivariant signature jumps given by Di Prisa in \cite[Section 7]{DP24}.
\begin{Def}\label{def: type0}
	An \textit{invariant Seifert surface of type $n$} for a directed strongly invertible knot $(K,\rho,h)$ is a connected, orientable surface $F\subset S^3$ such that $\partial F = K$ and:
	\begin{itemize}
		\item $F$ is $\rho$-invariant,
		\item $h = Fix(\rho)\cup F$,
		\item the surface $\hat{F}$ obtained by equivariantly cutting $F$ along $h$ is a $\rho$-invariant Seifert surface for the butterfly link $\hat{L}_b^n(K)$ (see \cite[Section 2.2]{DP24} for their definition).
	\end{itemize}
\end{Def}


	


\begin{Def}\label{def: diprisasignatures}
	We say that an \textit{equivariant Seifert form} over a ring $R$ is a pair $(\theta,\rho)$ where
	\begin{itemize}
		\item $\theta\colon M\times M \to R$ is a bilinear form on a free $R$-module $M$ of even rank,
		\item $\rho$ is a $R$-linear involution,
		\item $\theta(\rho(x),\rho(y)) = \theta(y,x)$ for every $x,y\in M$,
		\item $\theta - \theta^T$ is unimodular.
	\end{itemize}
\end{Def}
Given a strongly invertible $(K,\rho,h)$, an equivariant Seifert system associated with the knot is given by $(A,P)$, where $A$ is a Seifert matrix associated with an invariant Seifert surface $F$ of $K$ of type $0$, and $P$ is the matrix representing the action of $\rho$ on $H_1(F;\Z)$.

\begin{Def}\cite[Definition 7.1]{DP24}
	Let $(A,P)$ be a Seifert form given by a Seifert surface of type $0$ for $K $and let $\lambda\in \R$. Define the Hermitian matrix $A_\lambda$ as 
	\[
		A_\lambda = \frac{A + A^T}{2}((1 - \lambda)I - (1 + \lambda)P) + i(A - A^T).
	\]

	The \textit{equivariant signature} of $K$ in $\lambda$ is 
	\[
		\widetilde{\sigma}_\lambda(K) = \lim_{\epsilon \to 0}\frac{\sigma(A_{\lambda + \epsilon}) + \sigma(A_{\lambda - \epsilon})}{2},
	\]
	and the \textit{equivariant signature jump} in $\lambda$ is
	\[
		\widetilde{J}_\lambda(K) = \lim_{\epsilon \to 0}\frac{\sigma(A_{\lambda + \epsilon}) - \sigma(A_{\lambda - \epsilon})}{2}.
	\]
\end{Def}

\begin{Def}
	We say that a triple $(V,\beta,S)$ such that
	\begin{itemize}
		\item $V$ is a $\mathbb{Q}$-vector space,
		\item $\beta$ is a bilinear, symmetric and nondegenerate form on $V$,
		\item $S\colon V\to V$ is a linear isomorphism which is self-adjoint with respect to $\beta$
	\end{itemize}
	is a  \textit{symmetric structure} $\mathcal{S}$.
\end{Def}
\begin{Oss}
	Given an equivariant Seifert form $(V,\theta, \rho)$, if we define $\beta = \theta + \theta^T$ and $T$ as the endomorphism given by the composition 
	\[
		V \overset{\theta - \theta^T}{\longrightarrow} V^* \overset{(\theta + \theta^T)}{\longrightarrow} V,
	\]
	then $(V_+,\beta_{|_{V_+}},T^2_{|_{V_+}} = S)$ is a symmetric structure (see \cite[Section 6]{DP24} for details).
\end{Oss}
Thanks to symmetric structures, we have a different characterization of Di Prisa's equivariant signature jumps.
\begin{Prop}\cite[Proposition 7.5]{DP24}
	If $(A,P)$ is an equivariant Seifert form and $(V,\beta,S)$ is the associated symmetric structure, then for every $\lambda\in \R$ we have that $\widetilde{J}_\lambda(K) = -\sigma(V^\lambda, \beta)$, where $V^\lambda = \bigcup_{k>0} \ker((S-\lambda)^k)$.
\end{Prop}

Furthermore, \cite[Corollary 7.6]{DP24} implies that the equivariant signature jump does not depend on the type of the equivariant Seifert surface for $K$ for every $\lambda \in \R, \lambda \ne 1$. Therefore, it makes sense to write $\widetilde{J}_\lambda(K)$. This does not hold for equivariant signatures.
\vspace{5mm}

Equivariant signature jumps also provide a lower bound for the equivariant $4$-genus of a knot.
\begin{Teo}\cite[Theorem 7.7]{DP24}
	Given a directed strongly invertible knot $K$, for every $\lambda\in\mathbb{R},\lambda \ne 1$ we have that
	\[
		\widetilde{g}_4(K) \ge \frac{\abs{\widetilde{J}_\lambda(K)}}{4}.
	\]
\end{Teo}
\begin{Oss}\label{rmk: newbound}
	The bound given by \cite[Theorem 7.7]{DP24} can be improved: it can be shown that for every $\lambda_1,\lambda_2 > 1$ we have that
	\begin{equation}\label{eq: newbound}
		\widetilde{g}_4(K)\ge \frac{|\widetilde{\sigma}_{\lambda_1} - \widetilde{\sigma}_{\lambda_2}|}{8}.
	\end{equation}
	Indeed, observe that the type of the Seifert surface can be modified by performing a boundary connected sum of $F$ with the type $-1$ surface $G$, that is, the Seifert surface for the unknot of type -1 (see \cite{DP24} for more details), or with its mirror. The equivariant Seifert form of $G$ is given by 
	\[
		A_G = \begin{pmatrix}
			0 & 1 \\
			0 & 0
		\end{pmatrix}, 
		\qquad
		P_G = \begin{pmatrix}
			0 & 1 \\
			1 & 0
		\end{pmatrix}.
	\]
	Moreover, if $F' = F \natural G$ and $A'$ is the Seifert matrix associated with $F'$, then for every $\lambda > 1$ we have $A'_\lambda = A_\lambda \oplus A_{G,\lambda}$, where
	\[
		A_{G,\lambda} = \begin{pmatrix}
			-\frac{1+ \lambda}{2} & \frac{1 - \lambda}{2} + i \\
			\frac{1 - \lambda}{2} - i & -\frac{1+ \lambda}{2}
		\end{pmatrix}.
	\]
	It is immediate to see that the trace of this matrix is $-(1 + \lambda) < 0$, and the determinant is $\lambda - 1 > 0$; hence $\sigma(A_{G,\lambda}) = -2$. This term appears in each summand of $\widetilde{\sigma}_{\lambda_1} - \widetilde{\sigma}_{\lambda_2}$ with opposite signs, and this happens for every copy of G added to $F$. Therefore $|\widetilde{\sigma}_{\lambda_1} - \widetilde{\sigma}_{\lambda_2}|$ is independent by the type of Seifert surface of $K$.
	
	The inequality (\ref{eq: newbound}) now follows by combining
\[
	|\widetilde{\sigma}_{\lambda_1} - \widetilde{\sigma}_{\lambda_2}| \le |\widetilde{\sigma}_{\lambda_1}| + |\widetilde{\sigma}_{\lambda_2}|
\]
and the results in \cite[Remark 4.15, Theorem 4.19]{DP24}.
\end{Oss}
%
\section{New equivariant signatures via Blanchfield pairings}\label{sec: newsignatures}
Following the approach described in Section \ref{subsec: Signatures via Blanchfield}, we define new equivariant signatures and equivariant signature jumps via the equivariant Blanchfield pairing associated with a knot $K$.
\vspace{5mm}

In \cite{MP}, Miller and Powell defined an \textit{equivariant algebraic concordance group} $\widetilde{\mathcal{AC}}$ as the Witt group of \textit{equivariant Blanchfield pairings}. Given a strongly invertible knot $(K,\rho)$, they proved that the induced map $\rho_*$ is an anti-automorphism of the Alexander module $\mathcal{A}(K)$, that is, $\rho_*$ is a $\mathbb{Q}$-linear bijection satisfying
\[
	\rho_*(t^k \cdot x) = t^{-k} \rho_*(x),
\]
for every $k\in \Z$ and $x\in \mathcal{A}(K)$. Also, this map induces an isometry between $\mathcal{B}\ell_K$ and $\overline{\mathcal{B}\ell_K}$ given by 
\[
	\overline{\mathcal{B}\ell_K}(x,y) = \overline{\mathcal{B}\ell_K(x,y)}.
\]

\begin{Def}
	The triple $(\mathcal{A}(K), \mathcal{B}\ell_K, \rho_*)\in \widetilde{\mathcal{AC}}$ is an \textit{equivariant Blanchfield pairing} associated with the strongly invertible knot $(K,\rho)$.
\end{Def}

We divide the definition of these new invariants in two cases, depending on the symmetric factor of $\Delta_K(t)$ that we are considering. 
\subsection{The complex case}
Let us consider an equivariant Blanchfield pairing $(\mathcal{A}(K), \mathcal{B}\ell_K, \rhostar)$. Recall from Section \ref{subsec: blanchfield forms} that we are working with the space $H_{p_\theta(t)}^r$, that is a module over $\Lambda/p_\theta(t)^r\Lambda$, where $\Lambda = \R[t^{\pm 1}]$ and $r>0$, and with the quotient $V_{p_\theta(t)}^r = H_{p_\theta(t)}^r/p_\theta(t)H_{p_\theta(t)}^r$.
As before, let $p_\theta(t)$ be a symmetric irreducible factor for $\Delta_K(t)$. Since $\rhostar(t) = t^{-1}$, we have that $H_{p_\theta(t)}$ and consequently $V^r_{p_\theta(t)}$ are $\rhostar$-invariant.

\begin{Oss}
	Recall that $\rhostar(t) = t^{-1}$. When evaluating on the unit circle, the induced action is given by $\rhostar(\omega) = \omega^{-1}, \omega\in S^1$. Since $\omega^{-1} = \overline{\omega}$ for every unit complex number, we have that $\rhostar(i) = -i$ on the circle.
\end{Oss}

Let $\left(V^r_{p_\theta(t)}\right)^\rhostar = \{v\in V^r_{p_\theta(t)} | \rhostar(v) = v\}$ the subset of the fixed points of $\rhostar$ in the quotient.

\begin{Oss}\label{rmk: equalityofdimensions}
	Observe that $\left(V^r_{p_\theta(t)}\right)^\rhostar$ is the eigenspace for $\rhostar$ relative to the eigenvalue $1$, and that we can therefore write the space $V^r_{p_\theta(t)}$ as 
	\[
		V^r_{p_\theta(t)} = \left(V^r_{p_\theta(t)}\right)^\rhostar \oplus_\R t \left(V^r_{p_\theta(t)}\right)^\rhostar.
	\]
	This writing implies that $2\dim_\mathbb{C} = V^r_{p_\theta(t)} = \dim_\R V^r_{p_\theta(t)} = 2\dim_\R \left(V^r_{p_\theta(t)}\right)^\rhostar$ and so $\dim_\R\left(V^r_{p_\theta(t)}\right)^\rhostar = \dim_\C V^r_{p_\theta(t)}$.
\end{Oss}

\begin{Oss}\label{rmk: symmetry}
	By evaluating the map $bl_{r,p_\theta}(t)(K)$ defined in Definition \ref{def: blanchfieldpairing} in $x,y\in \left(V^r_{p_\theta(t)}\right)^\rhostar$ we have
	\begin{align*}
		bl_{r,p_\theta}(K)(x,y) = \mathcal{B}\ell_K(p_\theta(t)^{r-1}x, y) = \overline{\mathcal{B}\ell_K(\rhostar(p_\theta(t)^{r-1}x), \rhostar(y))} & = \overline{\mathcal{B}\ell_K(p_\theta(t)^{r-1}\rhostar(x), \rhostar(y))} \\
					& = \overline{\mathcal{B}\ell_K(p_\theta(t)^{r-1}x, y)} \\
					& = \mathcal{B}\ell_K(y,p_\theta(t)^{r-1}x) \\
					& = \mathcal{B}\ell_K(p_\theta(t)^{r-1}y,x) \\
					& = bl_{r,p_\theta}(K)(y,x),
	\end{align*}
	where the first equality comes from the fact that $\rhostar$ is an anti-isometry of the Blanchfield pairing.
	Therefore the form
	\[
		bl_{r,p_\theta}^{\rhostar}(K) \overset{\cdot}{=} (bl_{r,p_\theta}(K)(x,y))_{|{\left(V^r_{p_\theta(t)}\right)^\rhostar}}  
	\]
	is symmetric. Observe also that by definition of $\rhostar$ the following holds:
	\[
		bl_{r,p_\theta}^{\rhostar}(K)(x,y) = \overline{bl_{r,p_\theta}^{\rhostar}(K)(\rhostar(x),\rhostar(y))} = \overline{bl_{r,p_\theta}^{\rhostar}(K)(x,y)},
	\]
	hence $bl_{r,p_\theta}^{\rhostar}(K)(x,y)\in \R$.
\end{Oss}

\begin{Def}
	Let $0 < \theta < \pi$ and $r > 0$. The \textit{equivariant Blanchfield signature} associated with $\theta$ and $r$ is 
	\[
		\sigma_{r,\theta}^{\rhostar}(K) = \text{sign}(bl_{r,p_\theta}^{\rhostar}(K)).
	\]
\end{Def}

\begin{Prop}
	$\sigma_{r,\theta}^{\rhostar}(K) = \sigma_{r,\theta}(K)$ for every $0 < \theta < \pi$ and $r > 0$.
\end{Prop}
\begin{proof}
	Let $\mathcal{B} = \{ v_1,\dots,v_m\}$ be a real basis for the real vector space $\left(V^r_{p_\theta(t)}\right)^\rhostar$. The matrix $M$ representing $bl_{r,p_\theta}^{\rhostar}(K)$ is given by $M_{i,j} = bl_{r,p_\theta}^{\rhostar}(K)(v_i,v_j)$. 
	
	Remark \ref{rmk: equalityofdimensions} implies that $\mathcal{B}$ is also a complex basis for $V^r_{p_\theta(t)}$, and therefore the Hermitian pairing $bl_{r,p_\theta}(K)$ is represented with respect to $\mathcal{B}$ by the same matrix $M$. The conclusion follows.
	
\end{proof}

\begin{Oss}
	This result is the analogous of \cite[Proposition 7.3]{DP24}, where it is shown that the Levine--Tristram signatures coincide with the signatures $\widetilde{\sigma}_\lambda$ defined in Definition \ref{def: diprisasignatures} for $\lambda <  0$, and therefore the equivariant jump $\widetilde{J}_\lambda$ coincides with the classical jump.
\end{Oss}
%
%
\subsection{The real case}\label{subsec: realcase}
Now we focus on primary components of the Alexander module corresponding to irreducible factors of $\Delta_K(t)$ of degree $1$. Namely, consider $q_z(t) = t - z$ with $z\in \R\setminus\{\pm 1\}$. Clearly, this kind of factor is not symmetric, but we know that also its conjugate $q_z(t^{-1})$ appears in the decomposition of $\Delta_K(t)$ with the same power (see \cite{Lev89}); hence, we will work with $p_z(t) = (t - z)(t - z^{-1}), z\in \R$. 
\vspace{5mm}

For the sake of simplicity, we call $H_{p_z(t)}$ the direct sum of the $q_z(t)$-primary component and the $q_{z^{-1}}(t)$-primary component. For the same argument as above, we have that $H_{p_z(t)}$ is $\rhostar$-invariant. If $r > 0$ we can write
\[
	V_{p_z(t)}^r = \frac{H_{p_z(t)}^r}{(t-z)H_{p_z(t)}^r} \oplus  \frac{H_{p_z(t)}^r}{(t-z^{-1})H_{p_z(t)}^r} \overset{\cdot}{=} V_z^r \oplus V_{z^{-1}}^r.
\]
\begin{Lemma}\label{lemma: isotropy}
	The Blanchfield pairing $bl_{r,p_\theta}(K)$ is totally isotropic on both $V_z^r$ and $V_{z^{-1}}^r$.
\end{Lemma}
\begin{proof}
	If $[x],[y]\in V_z^r$, by definition we have $bl_{r,p_\theta}(K)([x],[y]) = f(t)\in \R(t)/\Lambda$. By sesquilinearity of $\mathcal{B}\ell_K$, it holds that
	\[
		(t - z)f(t) = \left(t^{-1} - z\right)f(t) = 0.
	\]
	Moreover, we have $(t^{-1} - z) = -\frac{z}{t}(t - z^{-1})$, and the equality above implies that $(t - z^{-1})f(t) = 0$.
	
	Since $z \ne \pm 1$ (they are not roots for the Alexander polynomial), the monomials $t - z$ and $t - z^{-1}$ are coprime, and by Bezout
	\[
		1 = a(t)(t - z) + b(t)\left(t - \frac{1}{z}\right).
	\]
	By multiplying each side of the equation by $f(t)$, we get $f(t) = 0$. This shows that $V_z^r \subset(V_z^r)^\perp$.
	
	An analogue argument shows that the same holds for $V_{z^{-1}}^r$.
	
\end{proof}

\begin{Oss}
	Lemma \ref{lemma: isotropy} implies that in a basis of $V_{p_z(t)}^r$ given by the decomposition $V_z^r \oplus V_{z^{-1}}^r$ the Blanchfield pairing is represented by the matrix
	\[
		B = \begin{pmatrix}
			0  & C \\
			D & 0
		\end{pmatrix}.
	\]
	This fact explains why we did not consider these factors in the definition of classic Blanchfield signatures: these spaces admit a metaboliser.
\end{Oss}

\begin{Oss}\label{rmk: isomorphism}
	Let $\left(V_{p_z(t)}^r\right)^\rhostar = \{v = ([x],[y])\in V_{p_z(t)}^r = V_z^r \oplus V_{z^{-1}}^r | \rhostar(v) = v\}$
	be the subspace of the fixed points of $\rhostar$. It is immediate to observe that $\rhostar([x]) = [\rhostar(x)] \in V_{z^{-1}}^r$ and $\rhostar(y) \in V_z^r$ and that, since $\rhostar^2 = id$ ,the following composition
	\[
		V_z^r \overset{\rhostar}{\to}  V_{z^{-1}}^r \overset{\rhostar}{\to} V_z^r
	\]
	implies that ${\rhostar}_{|{V_z^r}}$ is injective. The same argument shows that ${\rhostar}_{|{V_{z^{-1}}^r}}$ is injective and that it is the left inverse of ${\rhostar}_{|{V_z^r}}$. Hence, both maps  ${\rhostar}_{|{V_z^r}}$ and ${\rhostar}_{|{V_{z^{-1}}^r}}$ are isomorphisms between real vector spaces.
\end{Oss}

Let $v = ([x],[y]) \in \left(V_{p_z(t)}^r\right)^\rhostar$. By definition
\[
	(\rhostar([y]),\rhostar([x])) = \rhostar(v) = v = ([x], [y]) \iff [y] = [\rhostar(x)].
\]
This implies that there exists a well-defined isomorphism 
\[
	V_z^r \to \left(V_{p_z(t)}^r\right)^\rhostar, \qquad [x]\mapsto \left([x],[\rhostar(x)]\right).
\]

\begin{Def}\label{def: realblanchfieldpairing}
	Let $r > 0$ and $z\in \R\setminus\{\pm 1\}$. The \textit{equivariant Blanchfield pairing} associated with $r,z$ is the symmetric, bilinear map $bl_{r,p_z(t)}^\rhostar(K)\colon V_z^r \times V_z^r \to \R$ defined by
	\[
		bl_{r,p_z(t)}^\rhostar(K)([x],[y]) = \mathcal{B}\ell_K(p_z(t)^{r-1}x,\rhostar(y)).
	\] 
	The proof of the bilinearity and the symmetry is similar to the argument in Remark \ref{rmk: symmetry}.
\end{Def}

\begin{Def}\label{def: realblanchfieldsignature}
	Let $r > 0$ and $z\in \R\setminus\{\pm 1\}$. We define the \textit{equivariant Blanchfield signature} as
	\[
		\widetilde{\sigma}_{r,z}(K) = \text{sign}(bl_{r,p_z(t)}^\rhostar(K)).
	\]
\end{Def}

For these new objects, we can state a result similar to \cite[Corollary 1.7]{Lev89}.
\begin{Teo}\label{thm: invarianceforequivariantconcordance}
	Let $z\in \R \setminus \{\pm 1\}$ and let $(K,\rho)$ be a strongly invertible knot. The \textit{equivariant Blanchfield jump} for $K$ relative to $z$, defined as
	\[
		\widetilde{\mathcal{J}}_z(K) = \frac{1}{2}\sum_{r \text{odd}} \widetilde{\sigma}_{r,z}(K)
	\]
	is an invariant for equivariant concordance.
\end{Teo}

Theorem \ref{thm: invarianceforequivariantconcordance} is a direct consequence of the following result, together with additivity and the fact that $\widetilde{\mathcal{J}}_z(K^{-1}) = -\widetilde{\mathcal{J}}_z(K)$ (it is immediate by definition of the Alexander module and Blanchfield pairing).

\begin{Prop}\label{prop: vanishingforequivariantconcordance}
	Let $(K,\rho)$ be an equivariantly slice strongly invertible knot. Then $\widetilde{\mathcal{J}}_z(K) = 0$.
\end{Prop}
\begin{proof}[Proof of Proposition \ref{prop: vanishingforequivariantconcordance}]
	Let $(K,\rho)$ be an equivariantly slice knot and let $(\mathcal{A}(K),\mathcal{B}\ell_K,\rhostar)$ be the equivariant Blanchfield pairing associated with the knot. Let $E_D = B^4\setminus \nu(D^2)$ be the exterior in $B^4$ of the slice disc bounded by $K$. Miller and Powell \cite[Proposition 4.1]{MP} proved that this pairing is metabolic, and the metaboliser is the following subspace:
	\[
		P' = \{p\in \mathcal{A}(K) | kp\in P'' \text{ for some }k\in \Z\setminus\{0\}\},
	\]
	where $P'' = \ker(\mathcal{A}(K) \to H_1((E_D; \Z[t^{\pm 1}]))$. Let 
	\[
		K = \bigoplus_K p^k_z(t)H^{2k}_{p_z(t)}\oplus \bigoplus_K p^{k+1}_z(t)H^{2k+1}_{p_z(t)}.
	\]
	It is immediate to observe that
	\[
		K^\perp = \bigoplus_K p^k_z(t)H^{2k}_{p_z(t)}\oplus \bigoplus_K p^{k}_z(t)H^{2k+1}_{p_z(t)}.
	\]
	Since $p_z(t)$ is symmetric and the components $H^r_{p_z(t)}$ are invariant for every $r$, it follows that both $K$ and $K^\perp$ are $\rhostar$-invariant. If $\pi\colon K^\perp \to K^\perp/K$ is the projection, let
	\[
		P = \pi(P'\cap K^\perp). 
	\]
	From the $\rhostar$-invariance of $P'$ and $K^\perp$ it follows that $P$ is invariant under the projection of $\rhostar$ to the quotient. It follows that $P$ is an equivariant metaboliser for
	\[
		\frac{K^\perp}{K} = \bigoplus_{r\text{ odd}} V_{p_z(t)}^r =  \bigoplus_{r\text{ odd}} V_z^r \oplus  \bigoplus_{r\text{ odd}} V_{z^{-1}}^r.
	\] 
	We now need the following lemma.
	\begin{Lemma}\label{lemma: metaboliser}
		Consider $\overline{P} = P^{\rhostar} = P \cap (K^\perp/K)^{\rhostar}$ the subset of the fixed points of ${\rhostar}$. Then $\overline{P}$ is a metaboliser for $(K^\perp/K)^{\rhostar}$. 
	\end{Lemma}
	\begin{proof}
		First, observe that 
		\[
			(K^\perp/K)^{\rhostar} = \bigoplus_{r\text{ odd}} (V_{p_z})^\rhostar.
		\]
		By construction, since $\overline{P} \subset P$, $\overline{P}$ is isotropic. Remark \ref{rmk: isomorphism} implies that $\dim_\R V_z^r = \dim_\R V_{z^{-1}}^r$ for every $r > 0$ and $z\in \R\setminus\{\pm 1\}$, and so $\dim_\R (K^\perp/K) = 2d$. Moreover, $\dim_\R V_z^r = \dim_\R  (V_{p_z})^\rhostar$, hence
		\[
			\dim_\R (K^\perp/K)^\rhostar = \frac{1}{2} \dim_\R (K^\perp/K) = \dim P'.
		\]
		Write $P = P_z \oplus P_{z^{-1}}$, where $P_{z^{\pm 1}} = P\cap \bigoplus V_{z^{\pm 1}}^r$. By construction, $\rhostar$ sends $P_z$ to $P_{z^{-1}}$ and vice versa. We can use same argument of Remark \ref{rmk: isomorphism} to say that there exists an isomorphism between $P_z$ and $P_{z^{-1}}$ and an isomorphism between $P_z$ and $\overline{P}$. This yields to the following chain of equalities:
		\[
			\dim_\R \overline{P} = \dim_\R P_z = \frac{1}{2}\dim_\R P =  \frac{1}{2} \dim_\R (K^\perp/K)^\rhostar,
		\]
		as desired.
		
	\end{proof}
	Lemma \ref{lemma: metaboliser} implies the existence of a metabolizer for the Blanchfield form restricted to $(K^\perp/K)^\rhostar$, which coincides with $\bigoplus_{r \text{ odd}} (bl_{r,p_z(t)}^\rhostar(K))$, whence the conclusion.
	
\end{proof}

\begin{Teo}\label{thm: invarianceequivariantQconcordance}
	Let $(K,\rho)$ an equivariantly $\mathbb{Q}$-slice knot. Then $\widetilde{\mathcal{J}}_z(K) = 0$ for every $z > 0, z\ne 1$. If moreover the complexity $n$ of the rational slice disc is odd (see \cite{Cha06} for the definition), then the result holds for every $z<0, z \ne -1$.
\end{Teo}

\begin{proof}
	If $(K,\rho)$ is equivariant $\mathbb{Q}$-slice, Di Prisa and Savk \cite[Theorem B]{diprisa2024} proved that the Blanchfield pairing $\mathcal{B}\ell_K(t^n)$ defined on the module $\mathcal{A}_n(K)$ admits a  $\rho_*$-invariant metaboliser.

	First of all, recall that $\Delta_K(t^n)$ is the order of the module $\mathcal{A}\otimes_\Lambda \Lambda$. Therefore, if $p_z(t) = (t - z)(t - z^-{1})$ is a symmetric factor of $\Delta_K(t)$, then the polynomial 
	\[
		p_z(t^n) = (t^n - z)(t^n - z^{-1})
	\]
	is a symmetric factor of $\Delta_K(t^n)$. By definition of equivariant signature, we are only interested in the analysis of the factor $(t^n - z)$. If $w = z^{1/n}$, then 
	\[
		t^n - z = \prod_{j = 0}^{n-1} (t - \zeta^j w),
	\]
	where $\zeta = e^{\frac{2\pi i}{n}}$. Therefore, we have that
	\[
		\bigoplus_{r \text{ odd}}V_z^r = \bigoplus_{r\text{ odd}} \bigoplus_{j = 0}^{n-1} \frac{H_{p_w(t)}^r}{(t - \zeta^j w)H_{p_w(t)}^r} = \bigoplus_{r\text{ odd}} \left( V_w^r \oplus \bigoplus_{j = 1}^{n-1} \frac{H_{p_w(t)}^r}{(t - \zeta^j w)H_{p_w(t)}^r}\right).
	\]
	The only term that contributes to the equivariant signature is the term $j = 0$, which we denote by $V_w^r$: the remaining factors $(t - \zeta^j w), j \ne 0$, do not contribute to the real jump. It follows from this fact and from the discussion in Section \ref{subsec: invarianceQconcordance} that the Blanchfield signature on $V_z^r$ coincides with the value of the Blanchfield signature on $V_w^r$. Consequently, the equivariant Blanchfield signature for $K$ relative to $z$ can be computed by considering the equivariant Blanchfield pairing on $V_w^r$.
	Now the vanishing of the equivariant Blanchfield jump follows from \cite[Section 3]{Cha06}.
	
\end{proof}
Now Theorem \ref{thm: principal} is a direct consequence of the last result.

\begin{Oss}
If $z < 0$ and $n$ is even, then the polynomial $t^n - z$ does not have any real roots, so the module $\mathcal{A}_n(K)$ has no summand corresponding to $z$ with residue field $\mathbb{R}$. Therefore, the invariance for equivariant $\Q$-concordance of knots cannot be checked by using the above argument.
 
\end{Oss}
%
%
%
%
\section{A lower bound for the rational equivariant $4$-genus}\label{sec: rationalequivariant4genus}
In \cite[Section 5]{MP}, the authors express a lower bound for the equivariant $4$-genus related to the generating rank of the Alexander module. The \textit{generating rank} of a $\R[t^{\pm 1}]$-module $M$ is the number of elements in a generating set of minimal cardinality. We aim to find a similar result in the rational equivariant environment by using equivariant Blanchfield signatures defined in \ref{subsec: realcase}.

Let $(K,\rho)$ be a strongly invertible knot in $S^3$. We define its \textit{rational equivariant $4$-genus} as
\[
	\widetilde{g}_4^\mathbb{Q}(K) =  \min_\Sigma \text{genus}(\Sigma),
\]
where $\Sigma$ ranges among the orientable locally flat surfaces in a $\Q$-homology $4$-ball $W$ bounded by $K$ and who are invariant under the involution on $W$ which extends $\rho$.

\subsection{Building a new $4$-manifold}\label{subsec: newmanifold}
Let $(K,\rho_K)$ be a strongly invertible knot and let $\rho$ be an involution on the $\Q$-homology $4$-ball $W$ extending $\rho_K$. Suppose that $K$ bounds a genus $g$ surface $\Sigma$ in $W$ such that $\rho(\Sigma) = \Sigma$. Denote by $M_K = S_0^3(K)$.

Let $W_\Sigma = W \setminus \nu\Sigma$ be the complement of a tubular neighbourhood of the surface in $W$ (see \cite{friedl2025} for details on the existence of this neighbourhood). A Mayer-Vietoris argument leads to 
\[
	H_1(W_D;\mathbb{Q}) = \mathbb{Q},
\]
and hence $H_1(W_D;\Z)/\text{torsion}\cong \Z$. Let 
\[
	\phi\colon \pi_1(W_D) \to \Z
\]
be the projection to the quotient. This map sends the meridian $\mu$ of the surface in $n$, where $n$ is the complexity of the surface $\Sigma$.

The next result is the analogue of \cite[Proposition 5.1]{MP} in the context of rational homology $4$-balls.

\begin{Prop}\label{prop: newmanifold}
	Let $\Lambda = \R[t^{\pm 1}]$. In the above setting, there exists a $4$-manifold $Z$ with $\partial Z = M_k$ such that the following hold:
	\begin{enumerate}
		\item there exists a map $\phi_{_Z}\colon \pi_1(Z)\to \Z$ such that $\phi_Z\circ i = \phi$, where $i \colon M_K \to W_\Sigma$ is the inclusion,
		\item $H_1(Z,M_k;\Lambda_{\phi_Z})$ and $H_1(Z;\Lambda_{\phi_{_Z}})$ are torsion,
		\item the free part of $H_2(Z;\Lambda_{\phi_{_Z}})$ has rank $2g$,
		\item the submodule $\ker(H_1(M_k; \Lambda_{\phi \circ i})\to H_1(Z;\Lambda_{\phi_{_Z}}))$ is $\rho_*$-invariant.
	\end{enumerate}
\end{Prop}
\begin{proof}
	We would like to define the $4$-manifold $Z$ as
\[
	Z = W_\Sigma \bigcup_{S^1\times \Sigma} (S^1\times H),
\]
where $H$ is a $g$-handlebody with boundary $\Sigma \cup D^2$. In order to do that, some technicalities are needed. First, fix a trivialization of $\nu\Sigma$ and let 
\[
	f\colon H_1(\Sigma;\Z)\to \Z/n\Z, \qquad f(\alpha) = \phi(\alpha') \mod n,
\]
where $\alpha' = \{1\}\times \alpha \subset S^1\times \Sigma$. Observe that the framings of the normal bundle of $\Sigma$ in $W$ are classified by $ H^1(\Sigma;\Z)$. If we change the trivialization by $c\in H^1(\Sigma;\Z)$, then $\alpha'$ is sent to $\alpha' + c\mu$, and therefore
\[
	\phi(\alpha')\mapsto \phi(\alpha') + c\phi(\mu) = \phi(\alpha') + cn.
\]
This shows that $f$ is independent of the trivialization. Moreover, since $W$ is a rational $4$-ball, every closed surface in $W$ has self-intersection $0$. Applying this to $\Sigma \cup \hat{F}$, where $\hat{F}$ is a Seifert surface $F$ for $K$ pushed in $W$, shows that the trivialization of $\nu\Sigma$ induces the $0$-framing on $K$ and $\partial Z = M_k$.
\vspace{5mm}

Let $\widetilde{f}\colon H_1(\Sigma;\Z)\to \Z$ be the homomorphism with $\widetilde{f}(e_i) = \phi(e_i')$ on a fixed basis $\{e_1,\dots, e_{2g}\}$ for $H_1(\Sigma;\Z)$. Since the intersection form on $H_1(\Sigma;\Z)$ is unimodular, there exists $\alpha_1\in H_1(\Sigma;\Z)$ such that for every $\alpha \in H_1(\Sigma;\Z)$
\[
	\widetilde{f}(\alpha) = \alpha\cdot \alpha_1.
\]
We can extend $\alpha_1$ to a symplectic basis $\{\alpha_1,\dots,\alpha_g,\beta_1,\dots,\beta_g\}$ of $H_1(\Sigma;\Z)$. Let $H$ be the genus $g$ handlebody such that $L = \ker(H_1(\Sigma;\Z)\to H_1(H;\Z))$ is generated by $\alpha_1,\dots,\alpha_g$. With these choices, it follows that $f_{|_{L}} = 0$. 

Since $L$ is a direct summand of $H_1(\Sigma;\Z)$, we can choose $c\in  H^1(\Sigma;\Z)$ such that $c(\alpha_i) = -\phi(\alpha_i')/n$ on the elements of the basis, change the trivialization by $c$ and glue $S^1\times H$ along $S^1\times \Sigma$ using the new one.

Define $Z$ by using the handlebody $H$ defined above. Since 
\[
	\pi_1(Z) = \pi_1(W_\Sigma) *_{\pi_1(S^1\times \Sigma)}\pi_1(S^1\times H),
\]
we need to show that there exists a homomorphism $\psi\colon \pi_1(S^1\times H)\to \Z$ which coincides with $\phi$ on $S^1\times \Sigma$. 

Observe that $\pi_1(S^1\times H) \cong \Z \times F_{g}$, where $F_{g}$ is the free group on $g$ generators and $\Z$ is generated by the meridian $s$. 
On the first factor the choice is forced: define $\psi(s) = \phi(\mu) = n$. For the second factor, the above argument shows that $\phi$ vanishes on the generators of $\ker(\pi_1(\Sigma)\to \pi_1(H))$.

Step $(1)$ allows us to define $H_1(Z,M_k;\Lambda_{\phi_{_Z}})$ and $H_1(Z;\Lambda_{\phi_{_Z}})$ as usual. Now the rest of the proof is similar to \cite[Proposition 5.1]{MP}.

\end{proof}

The following results are the analogue of \cite[Proposition 5.3 - 5.5]{MP}, and the proofs are identical.
\begin{Prop}\label{prop: generatingrank}
	Let $K$ be a knot in $S^3$ and let $M_K = S_0^3(K)$ and let $Z$ be a $4$-manifold with $\partial Z = M_k$ given by Proposition \ref{prop: newmanifold}. Then the following hold:
	\begin{enumerate}
	\item for every $x\in TH_2(Z,M_k;\Lambda_{\phi_{_Z}})$ and every $y\in \ker(H_1(M_k; \Lambda_{\phi \circ i})\to H_1(Z;\Lambda_{\phi_{_Z}}))$ we have $\mathcal{B}\ell_K(t^n)(\partial x, y) = 0$.
	\item Let $d$ be the rank of $\Lambda_{\phi_Z}$-rank of $H_2(Z;\Lambda_{\phi_{_Z}})$. The generating rank of $\partial(TH_2(Z,M_k;\Lambda_{\phi_{_Z}}))$ is at least
	\[
		\frac{1}{2} \text{g-rk}(\mathcal{A}_n(K))- d,	
	\]
	where $\text{g-rk}(\mathcal{A}_n(K)) = \text{g-rk}(\mathcal{A}(K))$ is the generating rank of the module $\mathcal{A}_n(K)$ (see Section \ref{subsec: blanchfield forms} for its definition).
	\end{enumerate}
\end{Prop}

In this setting, if $K$ bounds a genus $g$ surface $\Sigma\subset W$, Miller and Powell proved in \cite[Theorem 1.2]{MP} that, if we consider the long exact sequence of the pair $(Z, M_k)$,
\[
	\dots \to H_2(Z,M_k;\Lambda_{\phi_{_Z}}) \overset{\partial}{\to} H_1(M_k; \Lambda_{\phi\circ i}) \overset{i_*}{\to} H_1(Z; \Lambda_{\phi_{_Z}}) \to \dots
\]
then the space $Q = \partial(TH_2(Z,M_k;\Lambda_{\phi_{_Z}}))$ is such that 
\[
	\text{g-rk} (Q) \ge \frac{1}{2} \text{g-rk}(\mathcal{A}(K)) - 2g.
\]


	

Let $p_z(t) = (t - z)(t - z^{-1})$ be a symmetric primary component of the Alexander polynomial. We already noted in Section \ref{subsec: invarianceQconcordance} that the Alexander polynomial of the module $\mathcal{A}_n(K)$ is $\Delta(t^n)$ and that $p_w(t) = (t - w)(t - w^{-1}), w^n = z$ is a symmetric primary component. Also, it is immediate to observe that $\mathcal{A}_n(K)_{(p_w(t))} = H_{p_w(t)}$ the $p_w(t)$-primary component of the Alexander module.
\vspace{5mm}
	
	Observe that an analogue of Proposition \ref{prop: generatingrank} holds if we work in the localised ring $\Lambda_{(p_w(t))}$, since the ring $\Lambda_{(p_w(t))}$ is still a PID. Therefore, we get
	\[
		\text{g-rk} (Q_{(p_w(t))}) \ge \frac{1}{2} \text{g-rk}(H_{(p_w(t))}) - 2g, \qquad Q_{(p_w(t))} = \partial(TH_2(Z,M_k;(\Lambda_{(p_w(t))})_{\phi_{_Z}}).
	\]
For the sake of simplicity, we will write $\Lambda$ instead of $\Lambda_{(p_w(t))}$, and we will not make explicit the coefficient extension.
\vspace{5mm}
	
We are now ready to prove Theorem \ref{thm: rationallowerbound}, which we recall for the reader's convenience.

\begin{Teo}[Theorem \ref{thm: rationallowerbound}]
	Let $(K,\rho_K)$ be an oriented knot in $S^3 = \partial W$, where $W$ is a rational $4$-ball, and let $\widetilde{g}_K^\mathbb{Q}$ be the genus of a surface $\Sigma$ properly embedded in $W$ such that $\partial\Sigma = K$ and $\Sigma$ is invariant under the involution $\rho$ of $W$ which extends $\rho_K$. Then for every $z> 0, z\ne 1$, we have
	\[
		\widetilde{g}_4^\mathbb{Q}(K) \ge \frac{\abs{\widetilde{\mathcal{J}}_z(K)} - 2k_z}{4},
	\]
	where $k_z$ is the maximal generating rank of any submodule $P$ of $H_{p_z(t)}$ which satisfies $\mathcal{B}\ell_K(x,y) = \mathcal{B}\ell_K(x,(\rho_K)_*y) = 0$ for every $x,y \in P$.
	
	If the complexity $n$ is odd, then the result holds for every $z<0, z\ne 1$.
\end{Teo}

\begin{proof}
	Recall the definition of the Alexander module from Section \ref{subsec: blanchfield forms}. Since $H_{p_w(t)} = \oplus_{i = 1}^m H_{p_w(t)}^r$, where $H_{p_w(t)}^r = (\Lambda/p_w(t)^r\Lambda)^{d_r}$, we have that
	\[
		\text{g-rk}(H_{p_w(t)}) = \sum_{i=1}^m \text{g-rk}(H_{p_w(t)}^r).
	\]
	If $m_r = \text{g-rk}(H_{p_w(t)}^r)$, then
	\[
		m_r = \dim_\mathbb{R} V_w^r,
	\]
	and therefore 
	\[
		\text{g-rk}(H_{p_w(t)}) =  \sum_{r\ge1} \dim_\mathbb{R} V_w^r \ge  \sum_{r\text{ odd}} \dim_\mathbb{R} V_w^r \ge 	\sum_{r\text{ odd}} \abs{\widetilde{\sigma}_{r,w}(K)} \ge \abs{\widetilde{J}_w(K)}.
	\]

	Eventually, we already observed in the proof of Theorem \ref{thm: invarianceequivariantQconcordance} that $\widetilde{J}_w(K) = \widetilde{J}_z(K)$ and that $\text{g-rk}(H_{p_w(t)}) = \text{g-rk}(H_{p_z(t)})$. 

	Let $k_w$ be the generating rank of a submodule $P_w$ of $H_{p_w(t)}$ such that
	\begin{equation}\label{eq: stability}
		\mathcal{B}\ell_K(t^n)(x,y) = \mathcal{B}\ell_K(t^n)(x,(\rho_K)_*y) = 0 \text{ for every } x,y \in P_w.
	\end{equation}
	The discussion in Section \ref{subsec: invarianceQconcordance} implies that this holds if and only if the image of $P_w$ in $H_{p_z(t)}$ under the inclusion map satisfies (\ref{eq: stability}) for the Blanchfield pairing $\mathcal{B}\ell_K$, and therefore $k_z = k_w$.

\end{proof}

\begin{Cor}\label{cor: squarefree}
	If $(K,\rho)$ is a strongly invertible (algebraically) slice knot such that its Alexander polynomial is square-free, then $k_z = 0$.
\end{Cor}
Now we are ready to prove Theorem \ref{thm: infinitesubgroup}, which we restate.
\begin{Teo}[Theorem \ref{thm: infinitesubgroup}]
	There exists a subgroup in $\ker \mathfrak{f}_\Q$ of $\widetilde{\mathcal{C}}_\mathbb{Q}$ which surjects onto $\Z^\infty$.
\end{Teo}  

\begin{proof}
	In \cite[Theorem 4.14]{Cha06}, Cha exhibits a family of infinitely many rational slice knots $K_a\subset S^3$. In particular, he showed that for every $a$ we have
	\[
		\Delta_{K_a}(t) = -a^2t^{-1} + 2a^2 + 1 - a^2 t. 
	\]
	This polynomial is square-free, and we can write $\Delta_{K_a}(t) = (t - z_a)(t - z_a^{-1})$, where $z_a$ is a real root.  	
	Moreover, the quotient $V_{z_a} = \mathcal{A}(K)/(t - z_a)$ has real dimension one, and therefore $\abs{\mathcal{J}(K_a)} = 1$ for every $a\ge 1$.
	
	Let $G$ be the subgroup of $\CTQ$ spanned by the knots $K_a$ for $a \ge 1$. By \cite[Theorem 4.14]{Cha06}, the group $G$ is a subgroup of $\ker \mathfrak{f}_\Q$, and eventually the discussion above implies that $G$ actually surjects onto $\Z^\infty$.
	
\end{proof}

\subsection{A concrete example}
Let $(K,\rhostar)$ be a strongly invertible algebraically slice knot with genus one. By the proof of \cite[Proposition 3.4]{MP}, we have that there exists a Seifert surface $F$ and a basis for $H_1(F)$ such that the Seifert matrix associated with $F$ is 
\[
	A = \begin{pmatrix}
		0 & q + 1 \\
		q & l
	\end{pmatrix},
	\qquad l,q \in \Z,
\]
and the Alexander module is 
\[
	\mathcal{A}(K) \cong \R[t^{\pm 1}]/(t - z)(t - z^{-1}), \qquad z = \frac{q+1}{q}.
\]
Observe that for $q \ne 0, -1$ we have $z > 0$. The space $V_z \cong \R[t^{\pm 1}]/(t - z)$ has real dimension $1$, generated by the element $y_1$, and the map $\rhostar_*$ induced by the involution acts as
\[
	\rhostar_*(y_1) = c y_2, \qquad c \in \R,
\]  
where $y_2$ is the generator of $V_{z^{-1}}$. The equivariant Blanchfield pairing $bl^\rhostar_{1, (t - z)}(K)$ is of the form
\[
	bl^\rhostar_{1, (t - z)}(K)(y_1, y_1) = c \mathcal{B}\ell_K(y_1,y_2) = C \frac{1}{t - z} \mod\R[t^{\pm 1}], \qquad C = -c l t^{-1}(1 - t)^2\frac{(q + 1)t - q}{q}.
\]
By evaluating in the pole $t = z$, we have
\[
	bl^\rhostar_{1, (t - z)}(K)(y_1, y_1) = -l c\frac{2q + 1}{q^3(q - 1)} \ne 0. 
\]
Let $(K_m,\rhostar_m)$ be the strongly invertible knot with $K_n = \#^m K$. Let $v = (v_1,\dots, v_m)\in \mathcal{A}(K_m)$, where $v_j = \lambda_j y_1,\lambda_j\in \R$, for every $j = 1,\dots, m$. Then
\[
	bl^\rhostar_{1,z}(v,v)(K_m)(v,v) = C\left(\sum_{j = 1}^m \lambda_j^2\right).	
\]
Therefore $\widetilde{\mathcal{J}}_z(K_m) = \widetilde{\sigma}_{1,z}(K_m) = \pm m$. Eventually, by Theorem \ref{thm: rationallowerbound} and \cite[Proposition 3.4]{MP} we have that $k_z = 0$ and
\[
	\widetilde{g}_4^\mathbb{Q}(K_m) \ge \frac{m}{4}.	
\]
In particular, if $K$ is slice, then it is also $\Q$-slice and therefore $\widetilde{g}_4^\mathbb{Q}(K_m) - g_4^\Q(K_m) \to \infty$ as $m \to \infty$.
\vspace{5mm}
\section{Di Prisa's equivariant signature jumps via equivariant Blanchfield signatures}\label{sec: fromminetodiprisa}
Recall that Di Prisa \cite[Section 7]{DP24} defined equivariant signature jumps via Seifert systems. We aim to prove that those signatures can be recovered by using our equivariant Blanchfield signatures. 
\vspace{5mm}

Let $(V,A,P)$ be a Seifert system. \cite[Theorem 4.12]{DP24} gives us a map which sends $(V,A,P)$ to the element $(\mathcal{A}(K),\mathcal{B}\ell_K,\rho_*)$ of the algebraic equivariant concordance group $\widetilde{\mathcal{AC}}$ (for details, see\cite{MP}), where $\rho_*(x) = P\bar{x}$.

Let $p_z(t) = (t - z)(t - z^{-1})$ be a symmetric factor of the Alexander polynomial $\Delta_K(t)$.  For our aim, it is sufficient to work with the Blanchfield pairing restricted to $H_{p_z(t)} \cong \mathcal{A}(K)\otimes \Lambda_{p_z(t)} , \Lambda = \R[t^{\pm 1}]$. Let $F$ be an equivariant Seifert surface for $K$. If $V = H_1(F;\R)$, we denote by $V_+$ the eigenspace relative to $1$ for $P$ and by $V_-$ the eigenspace relative to $-1$ (recall that $P$ is a linear involution over $V$). Let $\phi$ be the map
\[
	\phi\colon V_+\otimes \Lambda_{p_z(t)} \overset{i\otimes id}{\longrightarrow} V \otimes \Lambda_{p_z(t)} \overset{\pi}{\to} \frac{V\otimes \Lambda_{p_z(t)}}{(tA - A^T)(V\otimes \Lambda_{p_z(t)})} \cong H_{p_z(t)},
\]
where the second map is the projection to the quotient. Namely, 
\[
	\phi(x) = \left[\begin{pmatrix}
		x \\
		0
	\end{pmatrix}\right], \qquad x\in V_+\otimes \Lambda_{p_z(t)}.
\]

\begin{Lemma}\label{primo}
	The map $\phi$ is surjective.
\end{Lemma}
\begin{proof}
	If $\mathcal{B}_\pm = \{v_1^\pm,\dots,v_g^\pm\}$ is a basis for $V_\pm$, then $\mathcal{B} = \mathcal{B}_+ \cup \mathcal{B}_-$ is a basis for $V$. In such a basis, we have that
	\[
		A = \begin{pmatrix}
			B & C \\
			-C^T & D
		\end{pmatrix},
	\] 
	where $B$ and $D$ are symmetric and invertible. Therefore we can write
	\[
		tA - A^T = \begin{pmatrix}
			(t - 1)B & (1 + t)C \\
			-(1 + t)C^T & (t - 1)D
		\end{pmatrix}.
	\]
	To prove the surjectivity, we need to show that every element of the form $\left[\begin{pmatrix}
	0 \\
	y
	\end{pmatrix}\right]$ is the image of an element of $x\in V_+\otimes \Lambda_{p_z(t)}$. This happens if and only if there exists an element $\begin{pmatrix}
	\alpha \\
	\beta
	\end{pmatrix}$ such that
	\[
	(tA - A^T) \begin{pmatrix}
	\alpha \\
	\beta
	\end{pmatrix} = \begin{pmatrix}
	-x \\
	y
	\end{pmatrix}.
	\]
	Thus, we have to solve the following system
	\[
		\begin{cases}
			(t -1)B \alpha + (1+t)C\beta = -x\\
			-(1+t)C^T\alpha + (t - 1)D\beta = y
		\end{cases}.
	\]
	Choose $\alpha = 0$: then we can recover $\beta$ from the second row:
	\[
		\beta = (t - 1)^{-1}D^{-1} y. 
	\]
	Observe that, since we are in the localised context, $(t - 1)$ is invertible (it is coprime with $\Delta_K(t)$). Now we can put this expression of $\beta$ in the first row:
	\[
		x = - \frac{t+1}{t-1}CD^{-1}y,
	\]
	and $CD^{-1}y \in V_+$ (it immediately follows from the form of the matrix $A$).
	
\end{proof}
\begin{Lemma}\label{isomorphism}
	We have an isomorphism 
	\[
		\Phi \colon \frac{ V_+\otimes \Lambda_{p_z(t)}}{(S-\lambda(t)I) (V_+\otimes \Lambda_{p_z(t)})} \to H_{p_z(t)},
	\]
	where $\lambda(t) = \left(\frac{t-1}{t+1}\right)^2$.
\end{Lemma}
\begin{proof}
	Let $\phi$ be the surjective map defined in Lemma \ref{primo}. An element $x\in  V_+\otimes \Lambda_{p_z(t)}$ is in the kernel of $\phi$ if and only if there exists  $\begin{pmatrix}
	\alpha \\
	\beta
	\end{pmatrix}$ such that
	\[
		(tA - A^T) \begin{pmatrix}
	\alpha \\
	\beta
	\end{pmatrix} =  \begin{pmatrix}
	x \\
	0
	\end{pmatrix}.
	\]
	We have the system
	\[
		\begin{cases}
			(t -1)B \alpha + (1+t)C\beta = x\\
			-(1+t)C^T\alpha + (t - 1)D\beta = 0
		\end{cases}.
	\]
	As above, we can recover $\beta$ from the second row and put its expression in the first row. Hence, we get
	\[
		(t - 1)B\alpha + \frac{(1+t)^2}{t-1}CD^{-1}C^T\alpha = x.
	\]
	By recalling that the matrix $-B^{-1}CD^{-1}C^T$ represents $S$, if we factor out properly, the above expression becomes
	\[
		\frac{(t+1)^2}{t-1}B(\lambda(t)I - S)\alpha = x.
	\]
	Since $B$ is invertible, we get that $x\in \ker\phi$ if and only if $x\in \text{Im}(S^T-\lambda(t)I)$. We conclude by using the first isomorphism theorem.
	
\end{proof}
\begin{Oss}
	Recall that $V_+ = \bigoplus_\eta V^\eta$, where $V^\eta = \bigcup_{N>0}\ker(S - \eta)^N$ is an $S$-invariant subspace of $V_+$, and $V^{\eta_1}$ is orthogonal to $V^{\eta_2}$ whenever $\eta_1\ne\eta_2$. Hence, we can write
	\[
		 \frac{ V_+\otimes \Lambda_{p_z(t)}}{(S-\lambda(t)I) (V_+\otimes \Lambda_{p_z(t)})} =
		  \bigoplus_\eta\frac{V^\eta\otimes \Lambda_{p_z(t)}}{(S-\lambda(t)I) (V^\eta\otimes \Lambda_{p_z(t)})}
	\]
	
	In \cite{DP24}, Di Prisa showed that the roots $z,z^{-1}$ for $p_z(t)$ correspond to the root $\lambda_z = \left(\frac{z-1}	{z+1}\right)^2$ of the characteristic polynomial of $S$. In particular, if $P_z(s) = s - \lambda_z$ is the irreducible factor of the characteristic polynomial of $S$ relative to $\lambda_z$, then
	\[
		p_z(t) = \delta^{-1}P_z(t) = \frac{(t+1)^2}{4t}P_z(\lambda(t)) = \frac{(t+1)^2}{4t} (\lambda(t) - \lambda_z).
	\]
	This means that when we localise in $p_z(t)$, the operator $(S - \lambda(t)I)$ becomes invertible when applied to $V^\eta\otimes \Lambda_{p_z(t)}$ if $\eta \ne \lambda_z$. Therefore, the above direct sum simply becomes 
	\[
		\frac{V^{\lambda_z}\otimes \Lambda_{p_z(t)}}{(S-\lambda(t)I) (V^{\lambda_z}\otimes \Lambda_{p_z(t)})}.		
	\]
\end{Oss}
\begin{Oss}\label{classiuguali}
	The operator $S - \lambda(t)I$ acts as:
	\[
		(S - \lambda(t)I)(u\otimes 1) = Su\otimes 1 - u\otimes \lambda(t).
	\]
	In the quotient $[Su\otimes 1] = [u\otimes \lambda(t)]$.
\end{Oss}
\vspace{5mm}

We can now focus on the involution $\rho_*\colon H_{p_z(t)} \to H_{p_z(t)}$ defined as $\rho_*(x) = P\bar{x}$. In the basis $\mathcal{B}$ defined above, $P$ is represented by the matrix
\[
	\begin{pmatrix}
		I_g & 0 \\
		0 & -I_g
	\end{pmatrix}.
\]
The element $\mu(t) = \frac{t-1}{t+1}$ is odd under the action of the involution, hence $\lambda(t) = \mu(t)^2$ is even. Each element $f\in\Lambda_{p_z(t)}$ can be written as the sum of an even part and an odd part:
\[
 	f(\mu) = p(\mu^2) + \mu q(\mu^2). 
\]
Since the operator $S-\lambda(t)I = S - \mu(t)^2I$ only acts with even powers of $\mu$, it preserves both the even and the odd part.

Let $\alpha = [u \otimes p(t)]\in H_{p_z(t)}$. This element is fixed by $\rho_*$ if and only if
\[
	\rho_*(\alpha) = [u\otimes p(t^{-1})] = [u \otimes p(t)].
\]
The above discussion implies that this happens if and only if $p(t)$ is symmetric. As a consequence, we observe the following corollary.

\begin{Cor}\label{formadiBlanchfieldnuova}
	Let $\Lambda^{\text{Sym}} = \R[t + t^{-1}]_{p_z(t)}$. The isomorphism $\Phi$ defined in Lemma \ref{isomorphism} descends to an isomorphism
	\[
		\widetilde{\Phi}\colon \frac{V^{\lambda_z}\otimes \Lambda^{\text{Sym}}}{(S-\lambda(t)I)(V^{\lambda_z}\otimes \Lambda^{\text{Sym}})}\to (H_{p_z(t)})^{\rho_*}.
	\]
	The Blanchfield pairing of the knot $K$ restricted to the fixed points can be written as
	\[
		\mathcal{B}\ell_K (u,v) = 2\lambda(t) u^T (S - \lambda(t)I)^{-1}\beta^{-1} v.
	\]
	This map is a bilinear symmetric form.
\end{Cor}
\begin{proof}
	The first statement comes directly from the discussion above. 

	If $F$ is an equivariant Seifert surface for $K$ and $V = H_1(F;\R)$, then $(V,A,P)$ is a Seifert system and the triple $(V_+,\beta,S)$ is a symmetric structure, where $\beta$ is the bilinear form $A+A^T$, $S = T^2_{|_{V_+}}$, and $T$ is the endomorphism of $V$ given by the composition $(A+A^T)^{-1}(A-A^T)$.
	
	These formulas allow us to write $A -tA^T$ in function of $\beta$ and $T$: indeed,
	\begin{align*}
		 A + A^T & = \beta, \\
		 T = \beta^{-1}(A-A^T) & \iff A - A^T = \beta T.
	\end{align*}
	If we add the second expression to the first, we get $A = \frac{1}{2}\beta(I + T)$, whereas the subtraction of the second from the first gives $A^T = \frac{1}{2}\beta(I - T)$. Therefore
	\[
		A - tA^T = \frac{1}{2}\beta(I(1 -t) + T(1+t)) = \frac{t+1}{2}\beta\left(T - \frac{t-1}{t+1}I\right). 
	\]
	We can rewrite the term $(t -1)(A- tA^T)^{-1}$ that appears in the formula of the Blanchfield pairing (recall that we defined $\mu(t) = \frac{t-1}{t+1}$): 
	\begin{equation}\label{casino}
		(t -1)(A- tA^T)^{-1} = 2\mu (T - \mu I)^{-1}\beta^{-1}.
	\end{equation}
	To compute $(T - \mu I)^{-1}$, observe that 
	\[
		(T - \mu I)(T + \mu I) = T^2 - \mu^2 I,
	\]
	so $(T - \mu I)^{-1} = (T + \mu I)(T^2 - \mu^2 I)^{-1}$. 
	Since $P\circ T + T\circ P = 0$, we have that $T(V_\pm) = V_{\mp}$. Therefore $T$ is represented by the matrix $\begin{pmatrix}
	0 & T_{12} \\
	T_{21} & 0
	\end{pmatrix}$ and $T^2 = \begin{pmatrix}
	T_{12} T_{21} & 0 \\
	0 & T_{21}T_{12}
	\end{pmatrix}$, where $S = T_{12} T_{21}$.
	The equation (\ref{casino}) can be written as 
	\[
		2\mu T(T^2 - \mu^2 I)^{-1}\beta^{-1} + 2\mu^2 I (T^2 - \mu^2 I)^{-1}\beta^{-1},
	\]	
	where 
	\[
		2\mu T(T^2 - \mu^2 I)^{-1}\beta^{-1} = \begin{pmatrix}
			0 & 2\mu T_{12}(T_{21}T_{12} - \mu^2 I)^{-1}\beta_{|_{V_-}}^{-1} \\
			2\mu T_{21}(S - \mu^2 I)^{-1}\beta_{|_{V_+}}^{-1} & 0
		\end{pmatrix} = M
	\]
	and 
	\[
		2\mu^2 I (T^2 - \mu^2 I)^{-1}\beta^{-1} = \begin{pmatrix}
			2\mu^2(S - \mu^2 I)^{-1}\beta_{|_{V_+}}^{-1} & 0 \\
			0 & 2\mu^2(T_{21}T_{12} - \mu^2 I)^{-1}\beta_{|_{V_-}}^{-1}
		\end{pmatrix} = M'.
	\]
	Hence, the Blanchfield pairing is $\mathcal{B}\ell(u,v) = u^T(M + M')v$, with $u,v\in (H_{p_z(t)})^{\rho_*}$. But now the isomorphism $\widetilde{\Psi}$ tells that the elements $u,v$ correspond to elements in $V^{\lambda_z}\subset V_+$. Therefore $u^TM v = 0$ and 
	\[
		u^TM'v = 2\lambda(t)u^T(S - \mu^2 I)^{-1}\beta_{|_{V_+}}^{-1} v,
	\]
	as desired.
	
	To prove the symmetry, it is sufficient to observe that $\beta_{|_{V_+}}$ is represented by $2B$, $S$ is represented by $-B^{-1}CD^{-1}C^T$, and that
	\begin{align*}
		[(-B^{-1}CD^{-1}C^T  - \lambda(t)I)^{-1} B^{-1}]^T & = B^{-1}((-B^{-1}CD^{-1}C^T)^T  - \lambda(t)I)^{-1} \\
											   & = [(-CD^{-1}C^TB^{-1}  - \lambda(t)I)B]^{-1} \\
											   & = [-CD^{-1}C^T - \lambda(t)B]^{-1} \\
											   & = [B(-B^{-1}CD^{-1}C^T - \lambda(t)I)]^{-1} \\
											   & = (-B^{-1}CD^{-1}C^T  - \lambda(t)I)^{-1} B^{-1}.
	\end{align*}
	
\end{proof}

We now aim to find a convenient form for the restriction of the equivariant Blanchfield pairing on the space $(H_{p_z(t)})^{\rho_*}$ by using the isomorphism $\widetilde{\Phi}$ and the definition of $\mathcal{B}\ell_K$.

Observe that in  $\Lambda^{\text{Sym}}$ the polynomial $p_z(t)$ corresponds up to multiplication by units to $P_z(\lambda(t)) = \lambda(t) - \lambda_z$. Moreover, by Remark \ref{classiuguali} we have that
	\[
		p_z(t)[v\otimes 1] = [v \otimes P_z(\lambda(t))] = [(S - \lambda_z I)v\otimes 1].
	\]
	Therefore, the multiplication by $p_z(t)$ in $(H_{p_z(t)})^{\rho_*}$ corresponds to the application of the operator $N_z = S - \lambda_z I$ to $V^{\lambda_z}$, and we have that the map
\[
	\frac{V^{\lambda_z}\otimes \Lambda^{\text{Sym}}}{(S-\lambda(t)I)(V^{\lambda_z}\otimes \Lambda^{\text{Sym}})}\to V^{\lambda_z}, \qquad [v\otimes p(t)] \mapsto p(S)v
\]
is an isomorphism of $\Lambda[S]$-modules. Hence, we can see $\widetilde{\Phi}$ as an isomorphism between $V^{\lambda_z}$ to $ (H_{p_z(t)})^{\rho_*} = \bigoplus_{i=1}^m(H_{p_z(t)}^r)^{\rho_*}$. The modules of the direct sum were defined as $H_{p_z(t)}^r = (\Lambda/p_z(t)^r\Lambda)^{d_r}$, and	
	\[
		H_{p_z(t)}^r = 	(\Lambda/(t-z)^r\Lambda)^{d_r} \oplus (\Lambda/(t-z^{-1})^r\Lambda)^{d_r}.
	\]
	An argument similar to that used in Remark \ref{rmk: isomorphism} shows that the Blanchfield pairing is isotropic on each piece of this sum and $\rho_*$ switches the two components. In particular we can find an isomorphism between $(\Lambda/(t-z)^r\Lambda)^{d_r}$ and $(H_{p_z(t)}^r)^{\rho_*}$.

Eventually, recall that the equivariant Blanchfield pairing associated with $r > 0$ and $z\in\R, z\ne \pm 1$, is the map defined by
\[
	bl_{r,z}^{\rho_*}(K)([x],[y]) = \mathcal{B}\ell_K(p_z(t)^{r-1}x,Py),
\]
where $[x],[y]\in V_z^r \cong (V_{p_z(t)})^{\rho_*}$ and the isomorphism between real vector spaces is given by $[x]\mapsto [x] + [Px]$.	

If $u,v\in V^{\lambda_z}\otimes \Lambda^{\text{Sym}}$ are the two elements corresponding respectively to $x + Px$ and $y + Py$ through $\widetilde{\Phi}$, then  
\begin{align*}
	\mathcal{B}\ell_K(u,v) & = \mathcal{B}\ell_K(x + Px, y + Py) \\
					  & = \mathcal{B}\ell_K(x,y) + \mathcal{B}\ell_k (Px,Py) + \mathcal{B}\ell_K(x,Py) + \mathcal{B}\ell_K(Px,y) \\
					  & = \mathcal{B}\ell_K(x,Py) + \mathcal{B}\ell_K(Px,y)\\
					  & = 2 \mathcal{B}\ell_K(x,Py),
\end{align*}
where the third equality comes from the isotropy of $\mathcal{B}\ell_K$ on those spaces and the last equality comes from $\mathcal{B}\ell_K(x,y) = \overline{\mathcal{B}\ell_K(Px,Py)} = \mathcal{B}\ell_K(Px,Py)$, since we are working on real vector spaces. As a consequence, we can rewrite the equivariant Blanchfield pairing in the following way:
\[
	bl_{r,z}^{\rho_*}(K)([x],[y]) = \frac{1}{2}\mathcal{B}\ell_K(N_z^{r-1}u,v).
\]

By definition of $\mathcal{B}\ell_K$, the equivariant Blanchfield pairing on can be written as
\[
	bl_{r,z}^{\rho_*}(K)([x],[y]) = \frac{f(t)}{p_z(t)} \mod \R[t^{\pm 1}] \overset{ev_z}{\to} f(z) \in \R,
\]
and by sesquilinearity we have that $bl_{r,z}^{\rho_*}(K)([x],[y]) = p_z(t)^{r-1}\mathcal{B}\ell_K(x,Py)$, which implies that $\mathcal{B}\ell_K(x,Py) = \frac{f(t)}{p_z(t)^r} \mod \R[t^{\pm 1}]$.
	
If $u = \widetilde{\Phi}^{-1}(x + Px), v = \widetilde{\Phi}^{-1}(y + Py)$, then the formula given by Corollary \ref{formadiBlanchfieldnuova} together with the argument above imply that
\begin{align*}
	bl_{r,z}^{\rho_*}(K)(\bar{x},\bar{y}) = \frac{1}{2} p_z(t)^{r-1} 2\lambda(t) u^T (S - \mu^2 I)^{-1}\beta_{|_{V_+}}^{-1} v.
\end{align*}
Observe that $S - \lambda(t)I = N_z - (\lambda(t) - \lambda_z)I = N_z - p_z(t)I$ and
\[
	(N_z - p_z(t)I)^{-1} = -\frac{1}{p_z(t)}\left(I - \frac{N_z}{p_z(t)}\right)^{-1} = -\sum_{l = 0}^{r-1} \frac{1}{p_z(t)^{l+1}}N_z^l .
\]	
Hence we have
\[
	p_z(t)^{r-1} 2\lambda(t) u^T (S - \mu^2 I)^{-1}\beta_{|_{V_+}}^{-1} v = \frac{P(t)}{p_z(t)} \mod \R[t^{\pm 1}],
\]
where $P(t) = -2\lambda(t)u^T(N^{r-1}_z + \sum_{j = 0}^{r-2} N_z^j p_z(t)^{r-j-1})\beta^{-1}v$. By evaluating in $t = z$ we have
\begin{equation}\label{polynomial}
	P(z) = -2\lambda_z u^T(N^{r-1}_z \beta^{-1})v.
\end{equation}

By using the decomposition $(H_{p_z(t)})^{\rho_*} = \bigoplus_{i=1}^m(H_{p_z(t)}^r)^{\rho_*} $ and the isomorphism $\widetilde{\Phi}$, we get a decomposition in direct sum:
\[
	V^{\lambda_z} = \bigoplus_r W_r,
\]
where $W_r = \widetilde{\Phi}^{-1}(H_{p_z(t)}^r)^{\rho_*}$ is such that $(N_z^{r})_{|_{W_r}} = 0$ and $(N_z^{k})_{|_{W_r}} \ne 0$ for every $k < r$. 
\begin{Lemma}\label{ortogonalità}
	For $i\ne j$, the spaces $W_{r_i}, W_{r_j}$ are orthogonal with respect to the form $\beta_{|_{V_+}}$. 
\end{Lemma}
\begin{proof}
	Let $v_{r_i}\in W_{r_i}, v_{r_j}\in W_{r_j}$. Thanks to Corollary \ref{formadiBlanchfieldnuova} and the discussion above, we have
	\begin{equation}\label{schifo}
		\mathcal{B}\ell_K(\widetilde{\Phi}(v_{r_i}),\widetilde{\Phi}(v_{r_j})) = - 2\lambda(t) \sum_{l = 0}^{r-1} \frac{v_{r_i}^T N^l_z\beta^{-1} v_{r_j}}{p_z(t)^{l+1}}.
	\end{equation}
	By construction, $\widetilde{\Phi}(v_{r_i}) \in (H_{p_z(t)}^{r_i})^{\rho_*}, \widetilde{\Phi}(v_{r_j}) \in (H_{p_z(t)}^{r_j})^{\rho_*}$, hence $\mathcal{B}\ell_K(\widetilde{\Phi}(v_{r_i}),\widetilde{\Phi}(v_{r_j})) = 0$. This implies that all the coefficients of the rational function (\ref{schifo}) must vanish: in particular $v_{r_i}\beta^{-1} v_{r_j} = 0$. This argument shows that the spaces $W_{r_i}, W_{r_j}$ are orthogonal for $\beta^{-1}$, and therefore they are orthogonal for $\beta$. 
	
\end{proof}

Following the proof of \cite[Theorem 1.4]{Lev89}, let us consider
\[
	K = \bigoplus_{k} (\text{Im}(N_z^{k})\cap W_{2k}) \oplus \bigoplus_{k} (\text{Im}(N_z^{k + 1})\cap W_{2k+1}).
\]
It is immediate to observe that $K^\perp = \bigoplus_{k} (\text{Im}(N_z^{k})\cap W_{2k}) \oplus \bigoplus_{k} (\text{Im}(N_z^k)\cap W_{2k+1})$ and therefore
\[
	K^\perp/K = \bigoplus_{k} (\text{Im}(N_z^k)\cap W_{2k+1})/ (\text{Im}(N_z^{k + 1})\cap W_{2k+1}).
\]
By \cite[Lemma 3.1]{Lev89} we can compute $\sigma(V^{\lambda_z},\beta)$ by computing the signature of $\beta$ on each term of the sum above (since $K\subset K^\perp$). For the sake of simplicity, let $W_{k,z} = (\text{Im}(N_z^k)\cap W_{2k+1})/ (\text{Im}(N_z^{k + 1})\cap W_{2k+1})$. We have
\[
	\overline{\beta}([u],[v]) = \beta(N^k_z u, N^k_z v) = \beta(u,N^{2k}_z v) = \beta(u, N_z^{r-1}v),
\]
that is, $\overline{\beta}$ is represented by $\beta N_z^{r-1}$.

Eventually, observe that
\[
	\beta N_z^{r-1} = \beta^T (N_z^{r-1}\beta^{-1})\beta,
\]
that is, the two forms are congruent, and therefore they have the same signature. This argument combined with \ref{polynomial} implies that
\[
	\sigma_{r,z}^{\rho_*}(K) = - \sigma(W_{k,z},\beta), \qquad r = 2k + 1.
\]

\begin{Cor}\label{cor: recover}
	The equivariant signature jump defined by Di Prisa coincides with our equivariant signature jump up to a unit: for every $\lambda\in\R$
	\[
		\widetilde{J}_\lambda(K) = -\sigma(V^\lambda,\beta) = -\sum_{k} \sigma(W_{z,k},\beta) = \sum_{r \text{ odd}} \sigma_{r,z}^{\rho_*}(K) = \widetilde{\mathcal{J}}_z(K),
	\]
	where $z\in \R$ is such that $\lambda = \left(\frac{z - 1}{z + 1}\right)^2$. 
\end{Cor}

\begin{Cor}
	For every $\lambda\in \R$, the equivariant signature jump $\widetilde{J}_\lambda(K)$ does not depend on the half axis of the strongly invertible knot $(K,\rho)$.
\end{Cor}

\begin{Oss}
	Corollary \ref{cor: recover} answers the question left in \cite[Remark 6]{diprisa2024} and provide a different way to prove Theorem \ref{thm: infinitesubgroup}.
\end{Oss}

\section*{Acknowledgements}
I want to express my sincere gratitude to Alessio Di Prisa for his invaluable advice, supervision, and thorough feedback. My thanks also go to Professor Marco Marengon for putting me in touch with him.

\section*{Tool use}
AI. tools used:
- Grammarly: typesetting and grammar

\printbibliography[heading = bibintoc]

\end{document}